\documentclass[12pt]{amsart}
\usepackage{amssymb}
\usepackage{dsfont}
\usepackage{amsbsy}
\usepackage{amsmath}
\usepackage{mathtools}
\usepackage{microtype}
\usepackage[colorlinks,linkcolor=blue,citecolor=blue,hyperfootnotes=false]{hyperref}

\makeatletter
\renewcommand{\subsection}{\@startsection{subsection}{2}{\z@}{.5\linespacing\@plus.7\linespacing}{.25\linespacing}{\normalfont\normalsize\bfseries\raggedright}}
\makeatother

\hypersetup{urlcolor=black,pdftitle={A proof of Dar's conjecture},
  pdfauthor={Yude Liu, Xinbao Lu, Qiang Sun, Kaiwen Yang},pdfkeywords={Dar's conjecture, Brunn-Minkowski inequality, log-concave functions, symmetric gradient, R\'enyi entropy}}
\theoremstyle{remark}
\newtheorem*{remark}{Remark}
\theoremstyle{plain}
\newtheorem*{darconjecture}{Dar's conjecture}
\newtheorem{theorem}{Theorem}[section]
\newtheorem{lemma}[theorem]{Lemma}
\newtheorem{proposition}[theorem]{Proposition}

\numberwithin{equation}{section}
\newcommand{\R}{\mathbb R}
\newcommand{\Kn}{\mathcal K^n}
\newcommand{\Ko}{\mathcal K_o^n}
\newcommand{\Ball}{B^n}
\newcommand{\E}{\mathbb E}
\newcommand{\e}{\mathrm e}
\newcommand{\de}{d}
\newcommand{\dd}{\,d}
\newcommand{\ii}{\mathds{1}}
\newcommand{\intr}{\operatorname{int}}
\newcommand{\tr}{\operatorname{tr}}
\newcommand{\Z}{\mathcal Z}
\newcommand{\D}{\mathcal D}
\newcommand{\A}{\mathcal A}
\newcommand{\pa}{\partial}
\newcommand{\ve}{\varepsilon}
\newcommand{\T}{\top}
\newcommand{\sym}{\operatorname{sym}}
\newcommand{\diag}{\operatorname{diag}}
\newcommand{\law}{\overset{\mathrm{law}}{=}}
\newcommand{\dom}{\operatorname{dom}}
\newcommand{\re}{\operatorname{Re}}
\newcommand{\cov}{\operatorname{Cov}}
\newcommand{\proofstep}[1]{\par\smallskip\indent\textbf{Step~#1.}\enspace\ignorespaces}
\begin{document}
\begin{center}
{\Large\bfseries A proof of Dar's conjecture}
\end{center}

\vskip 20pt

\begin{center}
{{\bfseries Yude~~Liu\textsuperscript{1}\quad\quad Xinbao~~Lu\textsuperscript{2}\quad\quad Qiang~~Sun\textsuperscript{3}\quad\quad Kaiwen~~Yang\textsuperscript{2}}\\[6pt]
\small{\textsuperscript{1}School of Mathematical Sciences, Fudan University, Shanghai, 200433, China\\
\textsuperscript{2}School of Mathematical Sciences, Key Laboratory of Intelligent Computing and Applications (Tongji University), Ministry of Education, Tongji University, Shanghai, 200092, China\\
\textsuperscript{3}Shanghai Center for Mathematical Sciences, Fudan University, Shanghai, 200438, China}}
\end{center}

\vskip 10pt

\footnotetext{E-mail addresses: \begin{tabular}[t]{@{}l@{}}liuyude@fudan.edu.cn; xinbaolu@tongji.edu.cn; sunqiang@fudan.edu.cn;\\yangkaiwen@tongji.edu.cn.\end{tabular}}
\footnotetext{Research of the first author is supported by China Postdoctoral Science Foundation No.~2025M773080. Research of the second author is supported by NSFC No.~12501078. Research of the third author is supported by China Postdoctoral Science Foundation No. 2025M783084 and China National Postdoctoral Program for Innovative Talents No.~BX20250071.}

\begin{center}
\begin{minipage}{15cm}
{\bfseries Abstract} We prove Dar's conjecture, which strengthens the classical
Brunn--Minkowski inequality. In fact, we obtain a stronger form of the
conjecture by aligning the centroids of the two convex bodies.
This inequality admits a further refinement in terms of Laplace transforms.
We also characterize all equality cases.
As an application, we prove a $B$-theorem for R\'enyi entropy of every
order $p\in(0,\infty]$.


\vskip 5pt
{\hyphenpenalty=10000
\par}
\end{minipage}
\end{center}

\vskip 25pt
\section{\bf Introduction}
\vskip 5pt
The setting of this article is the $n$-dimensional Euclidean space, $\R^n$.
A \emph{convex body} in $\R^n$ is a compact convex set with nonempty interior.
Let $\Kn$ denote the class of
convex bodies in $\R^n$ and $\Ko$ the subclass of those containing
the origin in their interiors. Write $|\cdot|_k$ for $k$-dimensional
Lebesgue measure, or simply $|\cdot|$ when the dimension is clear.

The classical Brunn--Minkowski inequality is a marvelous result of combining
the two basic notions of vector addition and volume. It states that for all
$K,L\in\Kn$,
\[
 |K+L|^{\frac{1}{n}}\geqslant |K|^{\frac{1}{n}}+|L|^{\frac{1}{n}},
\]
with equality if and only if $K$ and $L$ are homothetic
(see~\cite[Theorem~7.1.1]{Sch}).
Here $K+L=\{x+y:x\in K,\,y\in L\}$ is the \emph{Minkowski sum} of $K$ and $L$.

In 1999, Dar~\cite{Dar} proposed a strengthening of the Brunn--Minkowski
inequality in terms of the maximal intersection volume
\[
 M(K,L)=\max_{z\in\R^n}|K\cap(L+z)|.
\]

\begin{darconjecture}
If $K,L\in\Kn$, then
\begin{equation}\label{original}
 |K+L|^{\frac{1}{n}}
 \geqslant M(K,L)^{\frac{1}{n}}
      +\left(\frac{|K|\,|L|}{M(K,L)}\right)^{\frac{1}{n}}.
\end{equation}
\end{darconjecture}

The improvement is strict unless one body contains a translate of the other.

Dar~\cite{Dar} proved~\eqref{original} for two ellipsoids and for
a simplex and its reflection in a point (see~\cite[p.~146]{XL}).
Xi and Leng~\cite[Theorem~1]{XL} proved the conjecture in $\R^2$
and characterized the equality cases. More recently, Xi~\cite{Xi}
gave a short unified proof of Dar's conjecture and the
log-Brunn--Minkowski inequality in $\R^2$.

In this paper, we prove Dar's conjecture in all dimensions. In fact,
we establish a stronger form of~\eqref{original} in which $M(K,L)$
is replaced by $|\widetilde K\cap \widetilde L|$, where
\[
 \widetilde K=K-c_K,\qquad c_K=\frac{1}{|K|}\int_K x\dd x.
\]

To describe the equality cases, we consider pairs $K,L\in\Ko$ of the form
\begin{equation}\label{classif}
 K=rK_1+K_2,\qquad L=K_1+rK_2,\qquad r>0,
\end{equation}
where $K_1$ and $K_2$ are compact convex sets in complementary subspaces
of $\R^n$. In particular, taking $K_1=\{0\}$ yields $L=rK$.

\begin{theorem}\label{thm:volume}
If $K,L\in\Kn$, then
\begin{equation}\label{dar}
 |K+L|^{\frac{1}{n}}\geqslant |\widetilde K\cap \widetilde L|^{\frac{1}{n}}
     +\left(\frac{|K|\,|L|}{|\widetilde K\cap \widetilde L|}\right)^{\frac{1}{n}}
\end{equation}
with equality if and only if the pair
$(\widetilde K,\widetilde L)$ has the form~\eqref{classif}.
\end{theorem}

The equality cases in~\eqref{original} and~\eqref{dar} coincide.

We next strengthen~\eqref{dar} by means of Laplace transforms.
For $K\in\Ko$, let
\[
 \Psi(K)=\min_{\xi\in\R^n}\int_K \e^{\xi\cdot x}\dd x.
\]
Then $\Psi(K)\leqslant |K|$, with equality if and only if $K$ is \emph{centered}, i.e., $c_K=0$.

\begin{theorem}\label{thm:optimized}
If $K,L\in\Ko$, then
\begin{equation}\label{opt}
 \Psi(K+L)^{\frac{1}{n}}
 \geqslant\Psi(K\cap L)^{\frac{1}{n}}
       +\left(\frac{\Psi(K)\Psi(L)}{\Psi(K\cap L)}\right)^{\frac{1}{n}}
\end{equation}
with equality if and only if the pair
$(K,L)$ has the form~\eqref{classif}.
\end{theorem}

For each fixed $n$, applying~\eqref{opt} to $\widetilde K$ and
$\widetilde L$ yields~\eqref{dar}, which in turn implies~\eqref{original}.
We show in Theorem~\ref{thm:equivalence} that the three
inequalities are equivalent when required to hold in all dimensions.

We derive~\eqref{opt} from an inequality for log-concave functions.
We first prove the existence of extremizers. The main difficulty is
to show that every extremizer admits a decomposition analogous
to~\eqref{classif}. To this end, we combine a variational argument
with a sharp matrix estimate based on the symmetric gradient.

The same method also yields a $B$-theorem for R\'enyi entropy of every order
(Theorem~\ref{entropic-B}). In particular, for all $K,L\in\Kn$, the function
\[
 t\longmapsto M(K,\e^tL)
\]
is log-concave on $\R$.

This article is organized as follows. In Section~\ref{prelim}, we
collect some basic facts on log-concave functions and derive the
first and second variation formulas. We prove the matrix estimate
in Section~\ref{matrix-section} and apply it in Section~\ref{functional}
to establish a functional form of Dar's inequality and characterize
the equality cases. In Section~\ref{geometry}, we prove
Theorems~\ref{thm:volume} and~\ref{thm:optimized}. Finally, in Section~\ref{entropy},
we apply the results of Section~\ref{matrix-section} to R\'enyi entropy.

\vskip 25pt
\section{\bf Preliminaries}\label{prelim}
\vskip 5pt
Write $x\cdot y$ for the inner product, $|x|$ for the Euclidean norm
and $\Ball$ for the closed unit ball. For a measurable set $A\subseteq\R^n$,
let $\ii_A$ denote its indicator function.

A convex function $V:\R^n\to\R\cup\{+\infty\}$ is called a \emph{potential}
if its domain $\dom V=\{x\in\R^n:V(x)<+\infty\}$ is an open neighborhood
of the origin. For a potential $V$, define
\begin{equation}\label{Z-def}
 \Z(V)=\inf_{\xi\in\R^n}\int_{\R^n}\e^{\xi\cdot x-V(x)}\dd x.
\end{equation}
If $K\in\Ko$ and $\e^{-V}=\ii_{\intr K}$, then $\Z(V)=\Psi(K)$.

\begin{lemma}\label{tail-estimate}
	Let $p$ be a log-concave probability density on $\R^n$. If
	$p\geqslant\delta>0$ on $\rho\Ball$ for some $\rho>0$, then there exist
	constants $C,\gamma>0$ depending only on $n,\delta,\rho$ such that
	\[
	p(x)\leqslant C\e^{-\gamma|x|}\qquad\text{for every }x\in\R^n.
	\]
\end{lemma}

\begin{proof}
	By log-concavity, we have
	\[
	1\geqslant\int_{\frac{x+\rho\Ball}{2}}p(y)\dd y
	\geqslant 2^{-n}|\rho\Ball|\sqrt{\delta p(x)}.
	\]
	Thus $p(x)\leqslant\frac{4^n}{\delta|\rho\Ball|^2}$.
	
	Since $\{p\geqslant\frac{\delta}{2}\}$ is convex and contains $\rho\Ball$, it follows that for $ x\in\{p\geqslant\frac{\delta}{2}\}\setminus\{0\}$,
	\[
	\frac{|B^{n-1}|\rho^{n-1}}{n}|x|=|\operatorname{conv}(\{x\}\cup (\rho B^n\cap x^\perp))|\leqslant |\{p\geqslant\frac{\delta}{2}\}|\leqslant\frac{2}{\delta}.
	\]
	Here and below $|B^0|=1$.
	Let $R=\frac{4n}{\delta|B^{n-1}|\rho^{n-1}}$ and
	$\gamma=\frac{\log 2}{R}$. Then $p(u)<\frac{\delta}{2}$ whenever $|u|=R$.
	
	For $|x|\geqslant R$, put $t=\frac{R}{|x|}$. Since $0<t\leqslant1$
	and $|tx|=R$, log-concavity gives
	\[
	p(0)^{1-t}p(x)^t\leqslant p(tx)<\frac{\delta}{2}
	\leqslant\frac{p(0)}{2}.
	\]
	Hence, by the uniform bound on $p$,
	\[
	p(x)\leqslant p(0)2^{-\frac{|x|}{R}}
	=p(0)\e^{-\gamma|x|}
	\leqslant\frac{4^n}{\delta|\rho\Ball|^2}\e^{-\gamma|x|}.
	\]
	For $|x|<R$, we have $\e^{-\gamma|x|}\geqslant\frac{1}{2}$.
	Thus, in both cases,
	$p(x)\leqslant\frac{2\cdot4^n}{\delta|\rho\Ball|^2}\e^{-\gamma|x|}$,
	as desired.
\end{proof}

For a potential $V$ with $\Z(V)<\infty$, set
\[
L_V(\xi)=\int_{\R^n}\e^{\xi\cdot x-V(x)}\dd x,\quad\text{and}\quad
p_\xi(x)=\frac{\e^{\xi\cdot x-V(x)}}{L_V(\xi)}
\ \text{when } L_V(\xi)<\infty.
\]

Observe that $L_V$ is lower semicontinuous on $\R^n$ and, by H\"older's inequality,
strictly log-convex on $\{\xi:L_V(\xi)<\infty\}$, and that
$L_V(\xi)\to+\infty$ as $|\xi|\to\infty$.
Hence there exists a unique $\xi_V\in\R^n$ such that $L_V(\xi_V)=\min_{\xi\in\R^n}L_V(\xi)=\Z(V)$. Furthermore, since $p_\xi$ is a log-concave probability density,
Lemma~\ref{tail-estimate} ensures exponential decay.
Differentiation under the integral sign gives
\[
\nabla\log L_V(\xi)
=\int_{\R^n}xp_\xi(x)\dd x.
\]
Thus, $\xi=\xi_V$ if and only if $\int_{\R^n}x p_\xi(x)\dd x=0$.

Let
\begin{equation}\label{tilt}
	\de\mu_V(x)=\frac{\e^{\xi_V\cdot x-V(x)}}{\Z(V)}\dd x.
\end{equation}
Then $\mu_V(\mathbb{R}^n)=1$ and $ \int x\dd\mu_V(x)=0$.

For $\ell\in\R^n$ and $\alpha\in\R$, let
$\widetilde V(x)=V(x)+\ell\cdot x+\alpha$.
Then $L_{\widetilde V}(\xi)=\e^{-\alpha}L_V(\xi-\ell)$,
and
\begin{equation}\label{affine-tilt}
	\xi_{\widetilde V}=\xi_V+\ell,\qquad
	\Z(\widetilde V)=\e^{-\alpha}\Z(V),\qquad
	\mu_{\widetilde V}=\mu_V .
\end{equation}

For any invertible matrix $D$, the substitution $x=Dy$ gives
\[
L_{V\circ D^{-1}}(\xi)=|\det D|\,L_V(D^\T\xi).
\]
Since $D^\T$ is invertible, taking the infimum over $\xi\in\R^n$ yields
$\Z(V\circ D^{-1})=|\det D|\,\Z(V)$.
By uniqueness of the minimizer, $D^\T\xi_{V\circ D^{-1}}=\xi_V$.
Thus, by~\eqref{tilt}, if $T\sim\mu_V$, then
$DT\sim\mu_{V\circ D^{-1}}$.

In particular, for $K\in\Ko$, take $V$ to be zero on
$\intr K$ and $+\infty$ elsewhere. Then $L_V$ is the
Laplace transform of $\ii_K$ and $\Z(V)=\Psi(K)$.
The unique minimizer $\xi_K$ of $L_V$ therefore satisfies
$\int_K x\e^{\xi_K\cdot x}\dd x=0$.
Taking $\xi=0$ yields $\Psi(K)\leqslant |K|$, with equality
if and only if $\xi_K=0$, that is, if $K$ is centered.

The functional $\Psi$ is strictly increasing under inclusion.
Indeed, if $K,L\in\Ko$ and $K\subsetneq L$,~then
\[
 \Psi(K)\leqslant\int_K\e^{\xi_L\cdot x}\dd x
 <\int_L\e^{\xi_L\cdot x}\dd x=\Psi(L).
\]

The remainder of this section is devoted to calculating the first and second derivatives of $\log\Z$. Let \(T\) be a random vector distributed according to \(\mu_V\), and let
\(\Sigma_T\) denote its covariance matrix. For a symmetric matrix
\(D\in\mathbb{R}^{n\times n}\) and \(v\in\mathbb C^n\), write
\(D[v]=v^*Dv\), where \(v^*\) denotes the conjugate transpose of \(v\).

Let \(f:\operatorname{dom}V\to\mathbb R\) be convex, and extend \(V+tf\)
by \(+\infty\) outside \(\operatorname{dom}V\). For one-sided
perturbations, we take \(t\geqslant0\) and assume
\(|f(x)|\leqslant C(1+|x|^2)\) on \(\dom V\) for some \(C>0\).
For two-sided perturbations, we assume that \(V+tf\) is convex for
sufficiently small \(|t|\). In the one-sided case, derivatives at zero
are taken from the right.

\begin{lemma}\label{derivative}
	For \(a\in\mathbb R^n\), let
	\(L(t)=\log\Z((V+tf)(\,\cdot+ta))\). Then
	\begin{equation}\label{residual}
		L'(0)=-\E f(T)-\xi_V\cdot a,\qquad
		L''(0)=\operatorname{Var}(f(T)) -\Sigma_T^{-1}\big[a+\E[Tf(T)]\big].
	\end{equation}
\end{lemma}

\begin{proof}
	Changing variables gives $L(t)=\inf_\xi I(t,\xi)$, where
	\[
	I(t,\xi)=\log\int_{\dom V}\e^{\xi\cdot x-V(x)-tf(x)}\dd x-t\xi\cdot a.
	\]
	By Lemma~\ref{tail-estimate},
$U_V(x)=V(x)-\xi_V\cdot x\geqslant\gamma|x|-C$
for some constants $C,\gamma>0$.

	In the one-sided case, convexity gives an affine lower bound
for $f$. This, together with the above bound on $U_V$ and
the assumption that $f$ has at most quadratic growth,
justifies differentiating twice under the integral sign
near $(0,\xi_V)$, with $t\geqslant0$.
	
	In the two-sided case, choose $s>0$ such that $U_V\pm sf$ are convex.
Since both functions admit affine lower bounds, we have
$s|f(x)|\leqslant U_V(x)+C_s(1+|x|)$ for some $C_s>0$.
Together with the lower bound on $U_V$, this implies that, for some $\ve,C'>0$,
\[
 U_V(x)\geqslant 2\ve\big(|x|+|f(x)|\big)-C'
 \qquad\text{for }x\in\dom V.
\]
Hence, for $|t|,|\xi-\xi_V|\leqslant\ve$,
\[
 (1+|x|^2+|f(x)|^2)\e^{\xi\cdot x-V(x)-tf(x)}
 \leqslant C''\e^{-\frac{\ve}{2}|x|}.
\]
Thus we may again differentiate twice under the integral sign.

	In the one-sided case, we first extend $I_\xi$ to a $C^1$ function by taking
$I_\xi(t,\xi)=2I_\xi(0,\xi)-I_\xi(-t,\xi)$ for $t<0$. Since
\[
 I_\xi(0,\xi_V)=\E T=0,\qquad
 I_{\xi\xi}(0,\xi_V)=\Sigma_T>0,
\]
the implicit function theorem yields a $C^1$ function $\xi(t)$ satisfying
\[
 \xi(0)=\xi_V,\qquad I_\xi(t,\xi(t))=0.
\]

	By the strict convexity of $\log L_{V+tf}$, $\xi(t)$ is the unique minimizer of $I(t,\cdot)$.
Hence $L(t)=I(t,\xi(t))$ and
\[
 L'(t)=I_t(t,\xi(t))+I_\xi(t,\xi(t))\cdot\xi'(t)=I_t(t,\xi(t)).
\]
In particular, $L'(0)=-\E f(T)-\xi_V\cdot a$.

	Differentiating $I_\xi(t,\xi(t))=0$ at $t=0$, we obtain
\[
 \Sigma_T\xi'(0)=-I_{\xi t}(0,\xi_V)=a+\E[Tf(T)].
\]
It follows that
\begin{align*}
 L''(0)
 &=I_{tt}(0,\xi_V)+I_{\xi t}(0,\xi_V)\cdot\xi'(0)\\
 &=\operatorname{Var}(f(T))-\Sigma_T^{-1}\big[a+\E[Tf(T)]\big].\qedhere
\end{align*}
\end{proof}

\vskip 25pt
\section{\bf A matrix estimate for log-concave measures}\label{matrix-section}
\vskip 5pt
Let $A,B$ be smooth convex functions on $\R^n$ with bounded Hessians and $W$ have density proportional to $\e^{-A-B}$. Assume that $W$
is \emph{isotropic}, that is, $\E W=0$ and $\E[WW^\T]=I$. To compute how the mean changes when $A$ and $B$ are translated
independently, consider, for $a,b,\xi$ near zero,
\begin{equation}\label{eq1}
\log\int_{\R^n}\e^{\xi\cdot w-A(w+a)-B(w+b)}\dd w.
\end{equation}
By Lemma~\ref{tail-estimate}, the density of $W$ decays
exponentially. This, together with the bounded Hessians of $A$ and $B$, provides a common integrable bound for the integrand
and its first and second derivatives when $a,b,\xi$ are
sufficiently close to zero. Thus the integral is finite,
and we may differentiate under the integral sign.

At $\xi=0$ the gradient of \eqref{eq1} with respect to $\xi$ is $\E W_{a,b}$,
where $W_{a,b}$ has density proportional to $\e^{-A(w+a)-B(w+b)}$. Since $\E W=0$, we have
\[
\left.D_a\E W_{a,b}\right|_{a=b=0}=-\E[W\nabla A(W)^\T]+\E W\,\E[\nabla A(W)]^\T=-\big(\E[\nabla A(W)W^\T]\big)^\T.
\]
Set $N=\E[\nabla A(W)W^\T]$. Since
$\E W_{a,a}=\E W-a=-a$, the chain rule gives
\[
 \left.D_a\E W_{a,b}\right|_{a=b=0}
 +\left.D_b\E W_{a,b}\right|_{a=b=0}
 =\left.D_h\E W_{h,h}\right|_{h=0}
 =-I.
\]
Therefore,
\[
 \left.D_b\E W_{a,b}\right|_{a=b=0}
 =-\E[W\nabla B(W)^\T]
 =-I+N^\T
 =-(I-N)^\T.
\]
The two preceding identities give
\[
 \left.\frac{d}{dt}\E W_{th,-th}\right|_{t=0}
 =-N^\T h+(I-N)^\T h
 =-(2N-I)^\T h.
\]
We next estimate the symmetric part of $2N-I$.

For $M\in\R^{n\times n}$, let $\sym M=\frac{M+M^\T}{2}$ and denote the
Hilbert--Schmidt norm of $M$ by $\|M\|=\sqrt{\tr(M^\T M)}$.

\begin{theorem}\label{matrix-thm}
For $A,B,W$ as above, the matrix $N$ satisfies
\begin{equation}\label{matrix}
 \|\sym(2N-I)\|^2\leqslant n.
\end{equation}
\end{theorem}

If $A=0$, then $N=0$, which implies the equality holds. By the definition of $N$, we have
$2N-I=\E\big[\nabla(A-B)(W)W^\T\big]$.
To prove~\eqref{matrix}, it suffices to show that for every
symmetric matrix $M$,
\[
 \big|\E[\nabla(A-B)(W)\cdot MW]\big|^2\leqslant n\|M\|^2.
\]
We shall write $Mw$ as the divergence of a symmetric matrix
field. Integration by parts will then bring in the Hessian of
$A-B$, for which convexity gives
\[
 -D^2(A+B)\leqslant D^2(A-B)\leqslant D^2(A+B).
\]

\subsection{Moment coordinates}\label{moments}
Let $\de\mu(x)=\e^{-V(x)}\dd x$ be a probability measure on $\R^n$
with $\int_{\R^n}x\dd\mu(x)=0$. Suppose for the moment that
$V\in C^\infty(\R^n)$ and
\begin{equation}\label{uniform}
 aI\leqslant H_V(x):=D^2V(x)\leqslant bI
 \qquad (x\in\R^n),
\end{equation}
where $0<a\leqslant b<\infty$.

\begin{proposition}\label{map}
There exists a strictly convex function $\phi\in C^\infty(\R^n)$
satisfying
\begin{equation}\label{map-bounds}
 (\nabla\phi)_\#(\e^{-\phi}\dd z)=\mu,\qquad
 \frac{1}{b}I\leqslant D^2\phi\leqslant\frac{1}{a}I.
\end{equation}
In particular, $\nabla\phi:\R^n\to\R^n$ is a diffeomorphism.
\end{proposition}

\begin{proof}
We use an entropic regularization of the relation $X=\nabla\phi(Z)$.
More precisely, for $0<\epsilon\leqslant1$, we seek a smooth
convex function $p=p_\epsilon$ and a pair of random vectors
$(X,Z)$ satisfying
\[
 \begin{gathered}
 X\sim\mu,\qquad
 \de\mathbb P_Z(z)=\frac{\e^{-p(z)}}{\int_{\R^n}\e^{-p}\dd z}\dd z,
 \quad\text{and}\\
 \E[X\mid Z]=\nabla p(Z),\qquad
 \cov(X\mid Z)=\epsilon D^2p(Z).
 \end{gathered}
\]
With the bound $D^2p\leqslant a^{-1}I$, this gives
\[
 \E|X-\nabla p(Z)|^2
 =\epsilon\E\tr D^2p(Z)\leqslant\frac{n\epsilon}{a}.
\]
It will then suffice to pass to the limit as $\epsilon\downarrow0$
after a suitable translation and normalization of $p$.

\proofstep{1}
Fix \(0<\epsilon\leqslant1\) and set \(q(x)=\frac12|x|^2\).
Let \(f\in C^{1,1}_{\rm loc}(\mathbb R^n)\) satisfy
\(\alpha I\leqslant D^2f\leqslant\beta I\) in the sense of
distributions, for some constants
\(0<\alpha\leqslant\beta<\infty\). Equivalently, \(f-\alpha q\)
and \(\beta q-f\) are convex. Define
\[
 \Lambda_\epsilon f(z)=\epsilon\log
 \int_{\mathbb R^n}
 \exp\left(\frac{z\cdot x-f(x)}{\epsilon}\right)\dd x.
\]
Since \(f-\alpha q\) is convex, it has an affine lower bound.
Hence \(f\) has a quadratic lower bound, and therefore
\(\Lambda_\epsilon f\) is finite and smooth on \(\mathbb R^n\). We claim that
\begin{equation}\label{transform}
 \frac{1}{\beta}I\leqslant D^2\Lambda_\epsilon f\leqslant\frac{1}{\alpha}I .
\end{equation}
Indeed, by substitution $x=y+\frac{z}{t}$ with $t>0$, we have
\[
 \Lambda_\epsilon f(z)-\frac{q(z)}{t}
 =\epsilon\log\int
 \exp\left(\frac{-tq(y)+(tq-f)(y+\frac{z}{t})}{\epsilon}\right)\dd y .
\]
For $t=\alpha$ the integrand is log-concave in $(y,z)$, so the
right side is concave by Pr\'ekopa's theorem~\cite[Theorem~6]{Pr}.
For $t=\beta$ the integrand is log-convex in $z$ for each $y$, and
H\"older's inequality gives convexity of the right side.

\proofstep{2}
Set
\(
 p=\Lambda_\epsilon(f+\epsilon V),\ g=\Lambda_\epsilon((1+\epsilon)p).
\) If $aI\leqslant D^2f\leqslant bI$, then~\eqref{uniform} gives
$(1+\epsilon)aI\leqslant D^2(f+\epsilon V)\leqslant(1+\epsilon)bI$.
Applying~\eqref{transform} first to $f+\epsilon V$ with
$\alpha=(1+\epsilon)a$ and $\beta=(1+\epsilon)b$,
and then to $(1+\epsilon)p$ with
$\alpha=1/b$ and $\beta=1/a$, we obtain
\begin{equation}\label{invariance}
 \frac{1}{b}I\leqslant(1+\epsilon)D^2p
 \leqslant\frac{1}{a}I,\qquad
 aI\leqslant D^2g\leqslant bI.
\end{equation}
We claim that $f$ can be chosen so that $g-f$ is affine.
Let
\[
 \mathcal C=\big\{f\in C^{1,1}_{\rm loc}(\R^n):
 aI\leqslant D^2f\leqslant bI,\quad
 f(0)=0,\quad \nabla f(0)=0\big\}.
\]
Clearly, $aq\in\mathcal C$ and $\mathcal C$ is convex.
For $f\in\mathcal C$, put
$(\mathcal Tf)(x)=g(x)-g(0)-\nabla g(0)\cdot x$.
By~\eqref{invariance},
\[
 (\mathcal Tf)(0)=0,\qquad \nabla(\mathcal Tf)(0)=0,\qquad
 aI\leqslant D^2(\mathcal Tf)=D^2g\leqslant bI.
\]
Thus $\mathcal T(\mathcal C)\subseteq\mathcal C$.

Let $\{f_j\}\subset\mathcal C$. For $x,y\in\R^n$,
\begin{align*}
 aq(x-y)&\leqslant f_j(x)-f_j(y)-\nabla f_j(y)\cdot(x-y)
 \leqslant bq(x-y),\\
 |\nabla f_j(x)-\nabla f_j(y)|&\leqslant b|x-y|.
\end{align*}
Taking $y=0$, we get
\[
 aq(x)\leqslant f_j(x)\leqslant bq(x),\qquad
 |\nabla f_j(x)|\leqslant b|x|.
\]
By Arzel\`a--Ascoli, passing to a subsequence if necessary,
we may assume that $f_j\to f$ in $C^1_{\rm loc}(\R^n)$.
Letting $j\to\infty$ in the above inequalities yields
\[
 aq(x-y)\leqslant f(x)-f(y)-\nabla f(y)\cdot(x-y)
 \leqslant bq(x-y).
\]
Hence $aI\leqslant D^2f\leqslant bI$ and
$f(0)=|\nabla f(0)|=0$. This proves the compactness of
$\mathcal C$.

To prove continuity, suppose that $h_j\to h$ in
$C^1_{\rm loc}(\R^n)$ and $D^2h_j\geqslant\alpha I$ for
some $\alpha>0$. Put
$K=\sup_j\big\{|h_j(0)|+|\nabla h_j(0)|\big\}<\infty$.
For $z\in R\Ball$, we have
\begin{align*}
 z\cdot x-h_j(x)
 &\leqslant R|x|-h_j(0)-\nabla h_j(0)\cdot x
             -\frac{\alpha}{2}|x|^2\\
 &\leqslant K+(R+K)|x|-\frac{\alpha}{2}|x|^2
 \leqslant K+\frac{(R+K)^2}{\alpha}
             -\frac{\alpha}{4}|x|^2.
\end{align*}
It follows by dominated convergence that
\[
 \int_{\R^n}(1+|x|)\sup_{z\in R\Ball}
 \left|
 \e^{\frac{z\cdot x-h_j(x)}{\epsilon}}
 -\e^{\frac{z\cdot x-h(x)}{\epsilon}}
 \right|\dd x\longrightarrow0.
\]
Recalling that
\[
 \nabla\Lambda_\epsilon h_j(z)
 =\frac{\displaystyle\int_{\R^n}x
 \e^{\frac{z\cdot x-h_j(x)}{\epsilon}}\dd x}
 {\displaystyle\int_{\R^n}
 \e^{\frac{z\cdot x-h_j(x)}{\epsilon}}\dd x},
\]
we conclude that
$\Lambda_\epsilon h_j\longrightarrow\Lambda_\epsilon h$ in $C^1_{\rm loc}(\R^n)$.
Applying this twice, first to $f_j+\epsilon V$ and then to
$(1+\epsilon)p_j$, gives
\[
 f_j\to f\quad\Longrightarrow\quad
 p_j\to p,\quad g_j\to g,\quad
 \mathcal Tf_j\to\mathcal Tf
 \qquad\text{in } C^1_{\rm loc}(\R^n).
\]
By the Schauder--Tychonoff fixed point
theorem~\cite[Theorem~5.28]{Rudin}, there exists
$f\in\mathcal C$ such that $\mathcal Tf=f$, i.e.,
\[
 g(x)-f(x)=\ell\cdot x+d,
 \qquad \ell=\nabla g(0),\quad d=g(0).
\]

\proofstep{3}
Put $\mathcal N_\epsilon=\int_{\R^n}\e^{-p(z)}\dd z$.
By the definitions of $p$ and $g$,
\[
 \int_{\R^n}\exp\left(\frac{z\cdot x-f(x)}{\epsilon}\right) \dd\mu(x)=\e^{p(z)/\epsilon},\qquad
 \int_{\R^n}\exp\left(\frac{z\cdot x-(1+\epsilon)p(z)} {\epsilon}\right)\dd z=\e^{g(x)/\epsilon}.
\]
Consider the probability measure on $\R^n\times\R^n$ given by
\[
 \de\mathbb P_{(X,Z)}(x,z)=
 \frac{1}{\mathcal N_\epsilon}
 \exp\left(\frac{z\cdot x-f(x)-(1+\epsilon)p(z)}
 {\epsilon}\right)\dd\mu(x)\dd z.
\]
Indeed, integrating first with respect to $x$ gives
$\de\mathbb P_Z(z)=\frac{\e^{-p(z)}}{\mathcal N_\epsilon}\dd z$,
whereas integration with respect to $z$ gives
\[
 \de\mathbb P_X(x)
 =\frac{\e^{(g(x)-f(x))/\epsilon}}{\mathcal N_\epsilon}\dd\mu(x)
 =\frac{\e^{(\ell\cdot x+d)/\epsilon}}{\mathcal N_\epsilon}\dd\mu(x).
\]
Moreover, for $u\in\R^n$,
\[
 \log\E[\e^{u\cdot X}\mid Z=z]
 =\frac{p(z+\epsilon u)-p(z)}{\epsilon}.
\]
Differentiating with respect to $u$ at $u=0$, we obtain
\begin{equation}\label{conditional}
 \E[X\mid Z]=\nabla p(Z),\qquad
 \cov(X\mid Z)=\epsilon D^2p(Z).
\end{equation}
Using the quadratic lower bound on \(p\), integration by parts yields
\[
 \mathbb E X=\mathbb E\nabla p(Z)
 =-\frac{1}{\mathcal N_\epsilon}\int\nabla(\e^{-p})\dd z=0.
\]
Since \(\mu\) is centered and the centering tilt is unique, \(\ell=0\).
Thus \(X\) has law \(\mu\).

Let $z_\epsilon$ be the unique minimum point of $p$ and put
\[
 Z_\epsilon=Z-z_\epsilon,\qquad
 \phi_\epsilon(z)=p(z+z_\epsilon)+\log\mathcal N_\epsilon.
\]
Then
$\de\mathbb P_{Z_\epsilon}(z)=\e^{-\phi_\epsilon(z)}\dd z$, $\nabla\phi_\epsilon(0)=0$.
It follows from~\eqref{conditional} and~\eqref{invariance} that
\[
 \E|X-\nabla\phi_\epsilon(Z_\epsilon)|^2
 =\E|X-\E[X\mid Z]|^2
 =\E\tr\cov(X\mid Z)
 =\epsilon\E\tr D^2p(Z)
 \leqslant\frac{n\epsilon}{(1+\epsilon)a}.
\]
For any bounded Lipschitz function $h$ on $\R^n$, we thus have
\begin{equation}\label{transport}
 \left|\int h\dd\mu -\int h(\nabla\phi_\epsilon)\e^{-\phi_\epsilon}\dd z\right|
 \leqslant\E|h(X)-h(\nabla\phi_\epsilon(Z_\epsilon))|
 \leqslant\operatorname{Lip}(h)\sqrt{\frac{n\epsilon}{a}}.
\end{equation}

\proofstep{4}
Recall that $q(z)=\frac12|z|^2$. By~\eqref{invariance},
\[
 \frac{q(z)}{2b}
 \leqslant\frac{q(z)}{(1+\epsilon)b}
 \leqslant\phi_\epsilon(z)-\phi_\epsilon(0)
 \leqslant\frac{q(z)}{(1+\epsilon)a}
 \leqslant\frac{q(z)}{a}.
\]
Since $\int_{\R^n}\e^{-\phi_\epsilon}\dd z=1$, we obtain
\[
 (2\pi a)^{\frac n2}
 \leqslant\e^{\phi_\epsilon(0)}
 =\int_{\R^n}\e^{\phi_\epsilon(0)-\phi_\epsilon(z)}\dd z
 \leqslant(4\pi b)^{\frac n2}.
\]
In particular,
\[
 \e^{-\phi_\epsilon(z)}
 \leqslant(2\pi a)^{-\frac n2}\e^{-\frac{|z|^2}{4b}},
 \qquad
 |\nabla\phi_\epsilon(z)|\leqslant\frac{|z|}{a}.
\]
As in Step~2, we may choose a sequence $\epsilon_j\downarrow0$
such that
$\phi_{\epsilon_j}\to\phi$ in $C^1_{\rm loc}(\R^n)$.
Passing to the limit in~\eqref{invariance} gives, in the sense
of distributions,
$\frac{1}{b}I\leqslant D^2\phi\leqslant\frac{1}{a}I$.
On the other hand, by dominated convergence and~\eqref{transport},
\[
 \int_{\R^n}h(\nabla\phi)\e^{-\phi}\dd z
 =\lim_{j\to\infty}\int_{\R^n}
 h(\nabla\phi_{\epsilon_j})\e^{-\phi_{\epsilon_j}}\dd z
 =\int_{\R^n}h\dd\mu
\]
for every bounded Lipschitz function $h$. This proves the
first assertion in~\eqref{map-bounds}.

For $z,w\in\R^n$, the Hessian bounds yield
\[
 \frac{1}{b}|z-w|
 \leqslant|\nabla\phi(z)-\nabla\phi(w)|
 \leqslant\frac{1}{a}|z-w|.
\]
Moreover, for each $x\in\R^n$,
\[
 \phi(z)-x\cdot z
 \geqslant\phi(0)+\frac{|z|^2}{2b}-|x||z|
 \longrightarrow+\infty\quad\text{as }|z|\to\infty.
\]
At the minimum point of $\phi(z)-x\cdot z$ we have
$\nabla\phi(z)=x$. Hence $\nabla\phi$ is a bi-Lipschitz
homeomorphism of $\R^n$ onto itself.

For any bounded Borel set $E\subset\R^n$, it follows that
\[
 |\nabla\phi(E)|
 =\int_{\nabla\phi(E)}\e^{V(x)}\dd\mu(x)
 =\int_E\e^{V(\nabla\phi(z))-\phi(z)}\dd z.
\]
Consequently, $\phi$ satisfies the Monge--Amp\`ere equation
$\det D^2\phi=\e^{V(\nabla\phi)-\phi}$
in the Alexandrov sense. The right-hand side is locally
Lipschitz and has a positive lower bound on each compact set.

Let \(\ell_0\) support \(\phi\) at \(z_0\). On the bounded section
\(\{\phi<\ell_0+h\}\), \(h>0\), the function \(\phi-\ell_0-h\)
vanishes on the boundary and has the same Monge--Amp\`ere measure as
\(\phi\). After an affine normalization of the section,
we obtain \(\phi\in C^{2,\alpha}_{\rm loc}\) for \(0<\alpha<1\)
by Caffarelli's interior regularity theorem~\cite{Caf}
(see~\cite[Theorem~2.20]{DF}). In dimension one, this follows directly
from the interval formula above.

Fix $1\leqslant i\leqslant n$. For $0<|h|<1$, let
\[
 u_h(z)=\frac{\phi(z+he_i)-\phi(z)}{h}
       =\int_0^1\pa_i\phi(z+the_i)\dd t
\]
and put
$\phi_t(z)=(1-t)\phi(z)+t\phi(z+he_i)$.
Observe that
\[
 \frac{\de}{\de t}\log\det D^2\phi_t
 =h\tr\big((D^2\phi_t)^{-1}D^2u_h\big),\qquad
 \frac{\de}{\de t}V(\nabla\phi_t)
 =h\nabla V(\nabla\phi_t)\cdot\nabla u_h.
\]
Integrating over $[0,1]$ and using
$\log\det D^2\phi=V(\nabla\phi)-\phi$, we get
\[
 \begin{gathered}
 \tr(A_hD^2u_h)=B_h\cdot\nabla u_h-u_h,\qquad \text{where}\\
 A_h=\int_0^1(D^2\phi_t)^{-1}\dd t,\qquad
 B_h=\int_0^1\nabla V(\nabla\phi_t)\dd t.
 \end{gathered}
\]
By~\eqref{map-bounds},
$\frac1b I\leqslant D^2\phi_t\leqslant\frac1a I$, $aI\leqslant A_h\leqslant bI$.
Moreover, for every $R>0$,
\[
 \sup_{0<|h|<1}
 \left(\|A_h\|_{C^\alpha(2R\Ball)}
 +\|B_h\|_{C^\alpha(2R\Ball)}
 +\|u_h\|_{C^{1,\alpha}(2R\Ball)}\right)<\infty,
\]
since $\phi\in C^{2,\alpha}_{\rm loc}(\R^n)$ and $V$ is smooth.
It follows from~\cite[Theorem~6.2]{GT} that
\[
 \|u_h\|_{C^{2,\alpha}(R\Ball)}
 \leqslant C_R\big(\|u_h\|_{C^0(2R\Ball)} +\|B_h\cdot\nabla u_h-u_h\|_{C^\alpha(2R\Ball)}\big)
 \leqslant C'_R.
\]
As $h\to0$, $u_h\to\pa_i\phi$ locally uniformly.
By compactness, $\pa_i\phi\in C^{2,\alpha}_{\rm loc}(\R^n)$ for each $i$.
Thus $\phi\in C^{3,\alpha}_{\rm loc}(\R^n)$ and
\[
 \tr\big((D^2\phi)^{-1}D^2\pa_i\phi\big)
 =\nabla V(\nabla\phi)\cdot\nabla\pa_i\phi-\pa_i\phi.
\]
Successive applications of the interior Schauder estimates
give $\phi\in C^\infty(\R^n)$. The assertion concerning
$\nabla\phi$ follows from the inverse function theorem.
\end{proof}

Let $\psi$ be the Legendre transform of $\phi$, i.e.,
$\psi(x)=\sup_{z\in\R^n}\{x\cdot z-\phi(z)\}$.
Recall that
\[
 \phi(z)+\psi(x)=x\cdot z
 \quad\Longleftrightarrow\quad
 x=\nabla\phi(z)
 \quad\Longleftrightarrow\quad
 z=\nabla\psi(x).
\]
Differentiating $\nabla\phi(\nabla\psi(x))=x$ gives
\begin{equation}\label{coordinates}
 \tau(x):=D^2\phi(\nabla\psi(x)),\qquad
 m(x):=D^2\psi(x)=\tau(x)^{-1}.
\end{equation}

Let $X\sim\mu$. For $g\in C_c^\infty(\R^n)$, we deduce
from~\eqref{map-bounds} and integration by parts that
\begin{equation}\label{stein}
 \begin{aligned}
 \E[Xg(X)]
 &=\int_{\R^n}\nabla\phi(z)g(\nabla\phi(z))
                 \e^{-\phi(z)}\dd z
 =-\int_{\R^n}g(\nabla\phi(z))\nabla(\e^{-\phi(z)})\dd z\\
 &=\int_{\R^n}D^2\phi(z)\nabla g(\nabla\phi(z))
                 \e^{-\phi(z)}\dd z
 =\E[\tau\nabla g].
 \end{aligned}
\end{equation}
In the terminology of Fathi~\cite[Theorem~2.3]{Fathi},
$\tau$ is a Stein kernel for $\mu$.

For two matrices $C,D$, write $C:D=\tr(C^\T D)$ and set
\begin{equation}\label{operator}
 \A g=x\cdot\nabla g-\tau:D^2g.
\end{equation}
If $f,g\in C^\infty(\R^n)$ and either $f$ or $g$ has compact
support, applying~\eqref{stein} to $f\pa_i g$ and summing
over $i$ yields
\[
 \E[fX\cdot\nabla g]
 =\sum_{i,j=1}^n\E[\tau_{ij}\pa_j(f\pa_i g)]
 =\E[\nabla f\cdot\tau\nabla g]+\E[f\,\tau:D^2g].
\]
Consequently,
$\E[f\A g]=\E[\nabla f\cdot\tau\nabla g]$.

We shall use the weighted Sobolev space
\[
 W^{1,2}(\mu)=\left\{g\in L^2(\mu):
 \int_{\R^n}|\nabla g|^2\dd\mu<\infty\right\},
\]
where $\nabla g$ denotes the weak gradient of $g$.

By a standard cutoff and mollification argument, for each
$g\in W^{1,2}(\mu)$ there exist $g_k\in C_c^\infty(\R^n)$ such that
$\|g_k-g\|_2+\|\nabla g_k-\nabla g\|_2\longrightarrow0$.
Since
\[
 |\E[X(g_k-g)]|
 \leqslant(\E|X|^2)^{\frac12}\|g_k-g\|_2,\qquad
 |\E[\tau\nabla(g_k-g)]|
 \leqslant\frac{1}{a}\|\nabla g_k-\nabla g\|_2,
\]
we see that~\eqref{stein} holds for all $g\in W^{1,2}(\mu)$.

\subsection{The symmetric gradient and an energy identity}\label{energy}

Let $\Sigma=\E[XX^\T]$, $\mathcal H=W^{1,2}(\mu;\R^n)$ and
$Df=(\pa_j f_i)_{i,j=1}^n$ for $f=(f_1,\ldots,f_n)\in\mathcal H$.
Given $M\in\R^{n\times n}$, we wish to find a symmetric matrix
field $T$ satisfying
\begin{equation}\label{goal}
 \E[Df:T]=\E[f(X)\cdot MX]\quad(f\in\mathcal H),\qquad
 \E\tr(H_V TmT)\leqslant\tr(M^2).
\end{equation}
A necessary condition on $M$ is easily obtained by taking
$f(x)=Cx$. Indeed, for every $C\in\R^{n\times n}$,
$C:\E T=\E[(CX)\cdot MX]=C:(M\Sigma)$.
Hence
$M\Sigma=\E T=(\E T)^\T=\Sigma M^\T$.
In particular, $S=\Sigma^{-\frac12}M\Sigma^{\frac12}$ is
symmetric and
$\tr(M^2)=\tr(S^2)=\|S\|^2\geqslant0$.

Since $m=\tau^{-1}$, we have
\[
 Df:T
 =\big(H_V^{-\frac12}Df\,\tau^{\frac12}\big):
   \big(H_V^{\frac12}T m^{\frac12}\big).
\]
The Cauchy--Schwarz inequality in $L^2(\mu)$ and the symmetry of $T$ then yield
\begin{equation}\label{pairing-bound}
 \big|\E[Df:T]\big|^2
 \leqslant\E\tr(H_V^{-1}Df\,\tau\,Df^\T)\,
           \E\tr(H_V TmT).
\end{equation}

Let $\delta_j$ denote the formal adjoint of $\pa_j$ in $L^2(\mu)$,
so that $\delta_j g=(\pa_j V)g-\pa_j g$. We write
\[
 \delta v=\delta_jv_j,\qquad (\delta T)_i=\delta_jT_{ij}
\]
for a vector field $v$ and a matrix field $T$, respectively.
Here and below, repeated indices are summed from $1$ to $n$.
The first identity in \eqref{goal} is then equivalent to
$\delta T=Mx$ in the sense of distributions.

By~\eqref{stein} and~\eqref{operator},
\[
 \delta\tau=x,\qquad
 \delta(\tau\nabla g)
 =x\cdot\nabla g-\tau:D^2g=\A g.
\]
Although $\delta(M\tau)=M\delta\tau=Mx$,
the matrix $M\tau$ is in general not symmetric.
We therefore consider the system
\begin{equation}\label{system}
 h=\sym Dv,\qquad T=\tau h\tau,\qquad
 \mathcal Lv=\delta T.
\end{equation}
In the particular case $v=\nabla g$, we have
$T=\tau D^2g\,\tau$.

Notice that $2h_{ij}=\pa_jv_i+\pa_iv_j$. Differentiating
and interchanging the indices gives
\begin{equation}\label{strain}
 \pa_{jk}v_i=\pa_jh_{ik}+\pa_kh_{ij}-\pa_ih_{jk}
\end{equation}
in the sense of distributions.

For $v\in C_c^\infty(\R^n;\R^n)$, recall~\eqref{system} and write
\[
 Y=\delta(\tau h\tau),\qquad
 P=Tm=\tau h,\qquad P^\T=h\tau.
\]
Although $T=T^\T$, in general $\tau h\ne h\tau$.
For $1\leqslant i\leqslant n$, put
\[
 J_i=\sym D(P^\T e_i),\qquad
 2(J_i)_{jk}=\pa_jP_{ik}+\pa_kP_{ij}.
\]

For $u,v\in\mathcal H$, let
\[
 \mathfrak b(u,v)
 =\sum_{i=1}^n\E\big[\nabla u_i\cdot\tau\nabla v_i-u_iv_i\big]
 =\E[Du:(Dv\,\tau)]-\E[u\cdot v].
\]
Since $0<\tau\leqslant a^{-1}I$, we have
\[
 \mathfrak b(u,v)=\mathfrak b(v,u),\qquad
 |\mathfrak b(u,v)|
 \leqslant\frac1a\|Du\|_2\|Dv\|_2+\|u\|_2\|v\|_2.
\]
If $u,v\in C_c^\infty(\R^n;\R^n)$, then
\[
 \mathfrak b(u,v)
 =\sum_{i=1}^n\E\big[u_i\delta(\tau\nabla v_i)-u_iv_i\big]
 =\sum_{i=1}^n\E[u_i(\A-I)v_i]
 =\E[u\cdot(\A-I)v].
\]
In particular, for any $C\in\R^{n\times n}$ and $v\in\mathcal H$,
we deduce from~\eqref{stein} that
\[
 \mathfrak b(Cx,v)=\mathfrak b(v,Cx)
 =C:\E[Dv\,\tau]-C:\E[v(X)X^\T]=0.
\]

\begin{lemma}\label{compact-id}
For $v\in C_c^\infty(\R^n;\R^n)$,
\begin{equation}\label{compact-energy}
 \E\tr(H_V TmT)+2\E m_{i\ell}\tr(J_i\tau J_\ell\tau)
 =\E\tr(DY\,P)+\mathfrak b(Y,v).
\end{equation}
\end{lemma}

\begin{proof}
Recall that $Y_j=\delta_kT_{jk}$ and $P=Tm$. Since
$\pa_i\delta_kT_{jk}=\delta_k\pa_iT_{jk}+\pa_{ik}V\,T_{jk}$,
integration by parts gives
\begin{align*}
 \E\tr(DY\,P)
 &=\E[P_{ij}\pa_iY_j]
 =\E[(\pa_kP_{ij})\pa_iT_{jk}]
   +\E[\pa_{ik}V\,P_{ij}T_{jk}]\\
 &=\frac12\E[(\pa_kP_{ij}+\pa_jP_{ik})\pa_iT_{jk}]
   +\E\tr(H_V TmT),
\end{align*}
where we have used $T_{jk}=T_{kj}$ and $PT=TmT$.
Hence
\begin{equation}\label{pair}
 \E\tr(DY\,P)-\E\tr(H_V TmT)=\E[J_i:\pa_iT].
\end{equation}

To compute $\pa_iT$, we differentiate $h=mTm$ and use $P=Tm$ to obtain
\[
 \pa_i h=m(\pa_iT)m+2\sym(P^\T\pa_i m).
\]
Since $m=D^2\psi$, we have $D(me_i)=\pa_i m$.
Writing $he_i=P^\T me_i$ and using \eqref{strain}, we obtain
\begin{align*}
 \pa_i h+D^2v_i
 &=2\sym D(he_i)\\
 &=2\sym\big(m_{i\ell}D(P^\T e_\ell)+P^\T\pa_i m\big)\\
 &=2m_{i\ell}J_\ell+2\sym(P^\T\pa_i m).
\end{align*}
Comparing the two expressions for $\pa_i h$, we conclude that
\begin{equation}\label{inverse-identity}
 m(\pa_iT)m=2m_{i\ell}J_\ell-D^2v_i.
\end{equation}
Taking the inner product of both sides of \eqref{inverse-identity}
with $\tau J_i\tau$ and using $m\tau=I$, we obtain
\begin{equation}\label{rem}
 J_i:\pa_iT
 =2m_{i\ell}\tr(J_i\tau J_\ell\tau)-(\tau J_i\tau):D^2v_i.
\end{equation}

We shall use the commutation formula
\begin{equation}\label{commute}
 \delta(\tau D^2g\,\tau)=\tau\nabla(\A-I)g.
\end{equation}
Indeed, let $L_i=\tau_{ij}\pa_{x_j}$ and denote by $L_i^*$
its adjoint in $L^2(\mu)$. By $\delta\tau=x$,
\[
 L_i^*u=\delta_j(\tau_{ij}u)
 =u\delta_j\tau_{ij}-\tau_{ij}\pa_{x_j}u
 =x_iu-L_iu.
\]
In the coordinates $x=\nabla\phi(z)$, we have
$L_i=\pa_{z_i}$, $L_ix_k=\tau_{ik}$, $L_iL_k=L_kL_i$.
Consequently,
\[
 (L_iL_k^*-L_k^*L_i)u
 =L_i(x_ku-L_ku)-x_kL_iu+L_kL_iu
 =(L_ix_k)u=\tau_{ik}u.
\]
Writing $g_k=\pa_{x_k}g$, we see that
\[
 L_k^*g_k=x_kg_k-\tau_{kj}\pa_{x_j}g_k=\A g,
 \qquad L_ig_k=(\tau D^2g)_{ik}.
\]
Hence
\begin{align*}
 [\delta(\tau D^2g\,\tau)]_i
 &=\delta_j\big(\tau_{kj}L_ig_k\big)
 =L_k^*L_ig_k\\
 &=L_iL_k^*g_k-\tau_{ik}g_k
 =L_i\A g-L_ig
 =[\tau\nabla(\A-I)g]_i.
\end{align*}

For $u\in C_c^\infty(\R^n;\R^n)$ and
$g\in C_c^\infty(\R^n)$, it follows from~\eqref{commute} that
\begin{align*}
 \E\big[(\tau(\sym Du)\tau):D^2g\big]
 &=\E\big[(\sym Du):(\tau D^2g\,\tau)\big]
 =\E\big[Du:(\tau D^2g\,\tau)\big]\\
 &=\E\big[u\cdot\delta(\tau D^2g\,\tau)\big]
 =\E\big[\tau u\cdot\nabla(\A-I)g\big].
\end{align*}
Take $u=P^\T e_i$ and $g=v_i$. Recalling that
\[
 \sym D(P^\T e_i)=J_i,\qquad
 \tau P^\T e_i=(P\tau)^\T e_i=Te_i,
\]
we obtain, after summation over $i$,
\begin{align*}
 \E[(\tau J_i\tau):D^2v_i]
 &=\E[Te_i\cdot\nabla(\A-I)v_i]
 =\E[T_{ij}\pa_j(\A-I)v_i]\\
 &=\E[(\delta_jT_{ij})(\A-I)v_i]
 =\E[Y\cdot(\A-I)v]
 =\mathfrak b(Y,v).
\end{align*}
Substituting into~\eqref{rem} and using~\eqref{pair} gives
\[
 \E\tr(H_V TmT)+2\E m_{i\ell}\tr(J_i\tau J_\ell\tau)
 =\E\tr(DY\,P)+\mathfrak b(Y,v).
\]
This completes the proof.
\end{proof}

\subsection{The divergence equation}\label{divergence}
To apply Lemma~\ref{compact-id} to $\mathcal Lv=Mx$, we seek
a sequence $v_k\in C_c^\infty(\R^n;\R^n)$ such that
\[
 \lim_{k\to\infty}\big(
 \|\mathcal Lv_k-Mx\|_2+\|D(\mathcal Lv_k)-M\|_2\big)=0.
\]
Let $\mathcal R$ denote the space of rigid motions, i.e.,
\[
 \mathcal R=\{x\mapsto u+Sx:
 u\in\R^n,\ S\in\R^{n\times n},\ S^\T=-S\},
\]
and let $\Pi$ be the orthogonal projection of
$L^2(\mu;\R^n)$ onto $\mathcal R$.

For $v\in C_c^\infty(\R^n;\R^n)$ and $w\in\mathcal H$,
we have, by~\eqref{system},
\begin{equation}\label{weak}
 \E[w\cdot\mathcal Lv]
 =\E[Dw:T]
 =\E[(\sym Dw):\tau(\sym Dv)\tau].
\end{equation}
In particular, if $w(x)=u+Sx\in\mathcal R$, then
$\sym Dw=\frac12(S+S^\T)=0$, $\E[w\cdot\mathcal Lv]=0$.
Also, recalling that $\E X=0$ and $M\Sigma=\Sigma M^\T$, we get
\[
 \E[w(X)\cdot MX]
 =u\cdot M\E X+\tr(S^\T M\Sigma)=0.
\]
Thus both $\mathcal Lv$ and $Mx$ belong to $\mathcal R^\perp$.

\begin{lemma}\label{range}
We have
\[
 \overline{\{\mathcal Lv:v\in C_c^\infty(\R^n;\R^n)\}}^{\mathcal H}
 =\mathcal H\cap\mathcal R^\perp.
\]
Moreover, for every $v\in C_c^\infty(\R^n;\R^n)$,
\begin{equation}\label{v-bound}
 \|v-\Pi v\|_{\mathcal H}+\|T\|_2+\|Tm\|_2
 \leqslant C\|\mathcal Lv\|_2.
\end{equation}
\end{lemma}

\begin{proof}
\proofstep{1}
We first establish a weighted Korn inequality
(see also~\cite[Theorem~1]{CDH}).
For $v\in C_c^\infty(\R^n;\R^n)$, observe that
\[
 2\|\sym Dv\|^2
 =\frac12\sum_{i,j=1}^n(\pa_iv_j+\pa_jv_i)^2
 =\|Dv\|^2+\pa_iv_j\,\pa_jv_i.
\]
Using $\delta_i\pa_j=\pa_j\delta_i-\pa_{ij}V$, we obtain
\begin{align*}
 \E[\pa_iv_j\,\pa_jv_i]
 &=\E[v_j\delta_i\pa_jv_i]
 =\E[v_j\pa_j(\delta_iv_i)]
   -\E[v_jv_i\pa_{ij}V]\\
 &=\E[(\delta_jv_j)(\delta_iv_i)]-\E[v^\T H_Vv]
 =\E(\delta v)^2-\E[v^\T H_Vv].
\end{align*}
Consequently,
\[
 2\E\|\sym Dv\|^2
 =\E\|Dv\|^2+\E(\delta v)^2-\E[v^\T H_Vv].
\]
Since $H_V\leqslant bI$, it follows by density that
\begin{equation}\label{korn-weak}
 \|Dv\|_2^2\leqslant2\|\sym Dv\|_2^2+b\|v\|_2^2,
 \qquad v\in\mathcal H.
\end{equation}

We claim that $\mathcal H$ is compactly embedded in
$L^2(\mu;\R^n)$. Indeed, for $g\in C_c^\infty(\R^n)$,
applying~\eqref{stein} to $x_ig^2$ and summing over $i$ gives
\begin{align*}
 \E[|X|^2g^2]
 &=\E[\tau_{ij}\pa_j(x_ig^2)]
 =\E[g^2\tr\tau]+2\E[gX\cdot\tau\nabla g]\\
 &\leqslant\frac{n}{a}\E g^2
 +\frac12\E[|X|^2g^2]+\frac{2}{a^2}\E|\nabla g|^2.
\end{align*}
Hence
\[
 \int_{\R^n}|x|^2g^2\dd\mu
 \leqslant\frac{2n}{a}\|g\|_2^2
          +\frac{4}{a^2}\|\nabla g\|_2^2.
\]
By approximation, the same inequality holds for
$g\in W^{1,2}(\mu)$. In particular, for $v\in\mathcal H$
and $R>0$,
\[
 \int_{\R^n\setminus R\Ball}|v|^2\dd\mu
 \leqslant\frac1{R^2}\int_{\R^n}|x|^2|v|^2\dd\mu
 \leqslant\frac{C}{R^2}\|v\|_{\mathcal H}^2.
\]
On each ball $R\Ball$, we have
$0<\min_{R\Ball}\e^{-V}\leqslant\e^{-V(x)}\leqslant\max_{R\Ball}\e^{-V}<\infty$.
The claim now follows from the Rellich compactness theorem
on balls and the above estimate.

We next show that
\[
 \|v\|_{\mathcal H}\leqslant C\|\sym Dv\|_2,
 \qquad v\in\mathcal H\cap\mathcal R^\perp.
\]
Otherwise, there exist $v_k\in\mathcal H\cap\mathcal R^\perp$
such that
$\|v_k\|_{\mathcal H}=1$, $\lim_{k\to\infty}\|\sym Dv_k\|_2=0$.
By compactness, passing to a subsequence, we may assume that
\[
 v_k\rightharpoonup v\quad\text{in }\mathcal H,\qquad
 v_k\to v\quad\text{in }L^2(\mu;\R^n).
\]
Thus $\sym Dv=0$ and $v\perp\mathcal R$. By~\eqref{strain},
$\pa_{jk}v_i=0$, $1\leqslant i,j,k\leqslant n$,
in the sense of distributions. Hence $v(x)=u+Sx$ for some
$u\in\R^n$ and $S^\T=-S$. It follows that
$v\in\mathcal R\cap\mathcal R^\perp=\{0\}$.
On the other hand, by~\eqref{korn-weak},
\[
 1=\|v_k\|_{\mathcal H}^2
 \leqslant2\|\sym Dv_k\|_2^2+(1+b)\|v_k\|_2^2
 \longrightarrow0,
\]
a contradiction.

Taking $w=v-\Pi v$ in~\eqref{weak} and observing that
$\sym Dw=\sym Dv$, we obtain
\begin{align*}
 \frac1{b^2}\|\sym Dv\|_2^2
 &\leqslant\E\|\tau^{\frac12}(\sym Dv)\tau^{\frac12}\|^2
 =\E[(v-\Pi v)\cdot\mathcal Lv]\\
 &\leqslant\|v-\Pi v\|_2\|\mathcal Lv\|_2
 \leqslant C\|\sym Dv\|_2\|\mathcal Lv\|_2.
\end{align*}
Therefore,
\[
 \|v-\Pi v\|_{\mathcal H}
 \leqslant C\|\sym Dv\|_2
 \leqslant C'\|\mathcal Lv\|_2.
\]
Furthermore, by~\eqref{system} and~\eqref{map-bounds},
\[
 \|T\|_2\leqslant\frac1{a^2}\|\sym Dv\|_2,\qquad
 \|Tm\|_2\leqslant\frac1a\|\sym Dv\|_2.
\]
This proves~\eqref{v-bound}.

\proofstep{2}
Let $F\in\mathcal H^*$ satisfy $F(\mathcal Lv)=0$ for every
$v\in C_c^\infty(\R^n;\R^n)$. By the Hahn--Banach theorem, it suffices
to show that $F$ vanishes on $\mathcal H\cap\mathcal R^\perp$.

Define a vector-valued distribution $u$ by
$\langle u,\e^{-V}w\rangle=F(w)$ for every test field $w$.
We shall prove that $u\in\mathcal R$.

By \eqref{weak}, $\mathcal L$ is formally self-adjoint in $L^2(\mu)$.
Thus, for every test field $v$,
\[
 \langle\mathcal Lu,\e^{-V}v\rangle
 =\langle u,\e^{-V}\mathcal Lv\rangle
 =F(\mathcal Lv)=0.
\]
Since $\e^{-V}$ is smooth and strictly positive, it follows that
$\mathcal Lu=0$ in the sense of distributions.

By \eqref{map-bounds}, $\tau\geqslant b^{-1}I$. Thus, for $p,q\in\R^n$,
the principal quadratic form of $\mathcal L$ satisfies
\begin{align*}
 \big\|\tau^{\frac12}\sym(pq^\T)\tau^{\frac12}\big\|^2
 &\geqslant\frac1{b^2}\|\sym(pq^\T)\|^2\\
 &=\frac1{2b^2}\big(|p|^2|q|^2+(p\cdot q)^2\big)\\
 &\geqslant\frac1{2b^2}|p|^2|q|^2.
\end{align*}
Hence $\mathcal L$ is strongly elliptic. Since its coefficients are smooth,
it follows from \cite[Corollary~7.20]{Grubb} that $u\in C^\infty(\R^n;\R^n)$.

\proofstep{3}
Let $h=\sym Du$. We first observe that for any
$\varphi\in C_c^\infty(\R^n)$,
\[
 \|\varphi h\|_2\leqslant C\big\|\,|u|\,|\nabla\varphi|\,\big\|_2.
\]
Indeed, multiplying $\mathcal Lu=0$ by $\varphi^2u$ and
integrating by parts, we get
\[
 \E[\varphi^2h:\tau h\tau]
 =-2\E[\varphi\,u\cdot(\tau h\tau)\nabla\varphi].
\]
In view of~\eqref{map-bounds}, the left-hand side is at least
$b^{-2}\|\varphi h\|_2^2$, whereas the absolute value of the
right-hand side is bounded by
$2a^{-2}\|\varphi h\|_2\big\|\,|u|\,|\nabla\varphi|\,\big\|_2$.
This proves the estimate.

Since $\sym D(\varphi u)=\varphi h+\sym(u\nabla\varphi^\T)$,
it follows from~\eqref{korn-weak} that
\[
 \|\varphi u\|_{\mathcal H}^2
 \leqslant C\int_{\R^n}
 (\varphi^2+|\nabla\varphi|^2)|u|^2\dd\mu.
\]
We apply this inequality with $\varphi=\chi^2$, where
$\chi(x)=\eta(x/R)$, $R\geqslant1$, and
$\eta\in C_c^\infty(\R^n)$ is chosen so that
$0\leqslant\eta\leqslant1$, $\eta=1$ on $\Ball$ and
$\eta=0$ outside $2\Ball$. The choice of $\chi^2$ is useful
here since
\[
 \varphi^2+|\nabla\varphi|^2
 =\chi^4+4\chi^2|\nabla\chi|^2
 \leqslant(1+C/R^2)\chi^2.
\]
Consequently, $\|\chi^2u\|_{\mathcal H}\leqslant C\|\chi u\|_2$,
with $C$ independent of $R$.

Since $\chi^2u$ is a test field, it follows from the definition of $u$ that
\[
 \|\chi u\|_2^2=F(\chi^2u)
 \leqslant\|F\|_{\mathcal H^*}\|\chi^2u\|_{\mathcal H}
 \leqslant C\|F\|_{\mathcal H^*}\|\chi u\|_2.
\]
Thus $\|\chi u\|_2\leqslant C\|F\|_{\mathcal H^*}$.

Taking $\varphi=\chi^2$ in the estimate for $\varphi h$, we obtain
\[
 \|\chi^2h\|_2
 \leqslant C\big\|\,|\chi u|\,|\nabla\chi|\,\big\|_2
 \leqslant\frac{C}{R}\|\chi u\|_2
 \leqslant\frac{C}{R}\|F\|_{\mathcal H^*}\longrightarrow0.
\]
Since $\chi=1$ on $R\Ball$, letting $R\to\infty$ yields $h=\sym Du=0$.
It follows from \eqref{strain} that $D^2u=0$, and hence $u\in\mathcal R$.

By the density of $C_c^\infty(\R^n;\R^n)$ in $\mathcal H$, the identity
$F(w)=\E[u\cdot w]$ holds for every $w\in\mathcal H$.
In particular, $F$ vanishes on $\mathcal H\cap\mathcal R^\perp$.
\end{proof}

We now combine Lemmas~\ref{compact-id} and \ref{range} to construct
a symmetric matrix field $T$ satisfying~\eqref{goal}.

\begin{proposition}\label{identity}
Let $M\in\R^{n\times n}$ satisfy $M\Sigma=\Sigma M^\T$.
Then the equation $\mathcal Lv=Mx$ has a smooth solution $v\in\mathcal H$,
unique up to the addition of a rigid motion.
Moreover,
\begin{equation}\label{energy-id}
 \tr(M^2)-\E\tr(H_V TmT)
 =2\E m_{i\ell}\tr(J_i\tau J_\ell\tau)\geqslant0.
\end{equation}
\end{proposition}

\begin{proof}
By the symmetry of $M\Sigma$, $Mx\perp\mathcal R$.
Fix a sequence of test fields $w_k$ satisfying
$Y_k=\mathcal Lw_k\to Mx$ in $\mathcal H$,
as in Lemma~\ref{range}.

For a test field $w$, let $Y=\mathcal Lw$, $u=w-\Pi w$ and denote by
$\mathcal Q(w)$ the left-hand side of \eqref{compact-energy} with $v=w$.

Since $TmT=P\tau P^\T$, it follows from \eqref{uniform} and \eqref{map-bounds}
that $\tr(H_V TmT)\asymp\|P\|^2$.
At each point, choose orthonormal coordinates in which
$m=\operatorname{diag}(\lambda_1,\ldots,\lambda_n)$.
Since $\tau=m^{-1}$ and $a\leqslant\lambda_i\leqslant b$, we have
\[
 m_{i\ell}\tr(J_i\tau J_\ell\tau)
 =\sum_{i,j,k}\frac{\lambda_i}{\lambda_j\lambda_k}|(J_i)_{jk}|^2
 \asymp\sum_i\|J_i\|^2.
\]
Applying \eqref{korn-weak} to each row of $P$ and recalling that
$J_i=\sym D(P^\T e_i)$, we obtain
\begin{equation}\label{J-bound}
 \mathcal Q(w)\asymp\|P\|_2^2+\sum_i\|J_i\|_2^2
 \asymp\|P\|_{W^{1,2}(\mu)}^2.
\end{equation}

Since $\E Y=0$, it follows from \eqref{stein} that $\mathfrak b(Y,\Pi w)=0$.
Hence, by \eqref{compact-energy} and \eqref{v-bound},
\begin{align*}
 \mathcal Q(w)
 &=\E\tr(DY\,P)+\mathfrak b(Y,u)\\
 &\leqslant C\|Y\|_{\mathcal H}\big(\|P\|_2+\|u\|_{\mathcal H}\big)\\
 &\leqslant C\|Y\|_{\mathcal H}\|Y\|_2.
\end{align*}
Combining this with \eqref{v-bound} and \eqref{J-bound}, we obtain
\[
 \|u\|_{\mathcal H}+\|P\|_{W^{1,2}(\mu)}
 \leqslant C\|Y\|_{\mathcal H}.
\]

Applying this estimate to $w_k-w_j$ and using the convergence of $Y_k$
in $\mathcal H$, we conclude that, for some $v\in\mathcal H$,
\[
 \begin{aligned}
 u_k=w_k-\Pi w_k&\longrightarrow v
 &&\text{in }\mathcal H,\\
 P_k=\tau\sym Du_k&\longrightarrow P=\tau\sym Dv
 &&\text{in }W^{1,2}(\mu).
 \end{aligned}
\]

By \eqref{coordinates}, $Dz=m$ and $\tau m=I$.
Since $\delta T_k=Y_k$, integration by parts and \eqref{stein} yield
\[
 \E P=\lim_{k\to\infty}\E[Y_kz^\T]
 =M\E[Xz^\T]=M\E[\tau m]=M.
\]
Passing to the limit in \eqref{compact-energy} and using $\mathfrak b(Mx,v)=0$, we obtain
\[
 \mathcal Q(v)=\lim_{k\to\infty}\mathcal Q(w_k)
 =\tr(M\E P)=\tr(M^2).
\]
This proves \eqref{energy-id}.

For every test field $u$, the formal symmetry of
$\mathcal L$ gives
\[
 \E[v\cdot\mathcal Lu]
 =\lim_{k\to\infty}\E[u\cdot Y_k]
 =\E[u(X)\cdot MX].
\]
This determines $v$ modulo $\mathcal R$ by
Lemma~\ref{range}, and $v$ is smooth by
\cite[Corollary~7.20]{Grubb}.
\end{proof}

\subsection{Linear tests and the matrix estimate}\label{linear-tests}
\begin{theorem}\label{linear-thm}
If $M\Sigma$ is symmetric, then for $f\in W^{1,2}(\mu;\R^n)$,
\begin{equation}\label{linear}
 \big|\E[f(X)\cdot MX]\big|^2
 \leqslant \tr(M^2)\,\E\tr(H_V^{-1}Df\,\tau\,Df^\T).
\end{equation}
\end{theorem}

\begin{proof}
By Proposition~\ref{identity}, there exists a symmetric
matrix field $T$ satisfying~\eqref{goal}. Applying
\eqref{pairing-bound} to this $T$ proves the theorem.
\end{proof}

For instance, taking $f=\nabla V$ and $M=I$ gives equality
in~\eqref{linear}, as
\begin{equation}\label{trace}
 \E\tr(H_V\tau)=\E[X\cdot\nabla V(X)]=n
\end{equation}
by~\eqref{stein} and integration by parts.

\begin{proof}[Proof of Theorem~\ref{matrix-thm}]
Let $M$ be a symmetric matrix. For $\epsilon>0$, let $W_\epsilon$ have
density proportional to
\[
 \exp\left(-A(x)-B(x)-\frac{\epsilon}{2}|x|^2\right)
\]
and denote its mean and covariance matrix by $q_\epsilon$ and
$\Sigma_\epsilon$, respectively. Let $X=W_\epsilon-q_\epsilon$ and
denote its density by $\e^{-V}$. Then $V$ satisfies \eqref{uniform}.

For $f(x)=\nabla(A-B)(x+q_\epsilon)$, the convexity of $A$ and $B$ implies
\[
 -H_V\leqslant Df\leqslant H_V.
\]
Consequently,
\[
 \big(H_V^{-\frac12}Df\,H_V^{-\frac12}\big)^2\leqslant I,
 \qquad\text{and hence}\qquad
 Df\,H_V^{-1}Df\leqslant H_V.
\]

Taking $M_\epsilon=M\Sigma_\epsilon^{-1}$, we have $M_\epsilon\Sigma_\epsilon=M$.
Thus, by \eqref{linear} and \eqref{trace},
\begin{align*}
 \big|\E[f(X)\cdot M_\epsilon X]\big|^2
 &\leqslant\tr(M_\epsilon^2)\,\E\tr(Df\,H_V^{-1}Df\,\tau)\\
 &\leqslant\tr(M_\epsilon^2)\,\E\tr(H_V\tau)\\
 &=n\tr(M_\epsilon^2).
\end{align*}

Since $\nabla(A-B)$ grows at most linearly, letting $\epsilon\downarrow0$
and applying dominated convergence, we obtain $q_\epsilon\to0$,
$\Sigma_\epsilon\to I$ and
\[
 |(2N-I):M|^2
 =\big|\E[\nabla(A-B)(W)\cdot MW]\big|^2
 \leqslant n\|M\|^2.
\]
Taking $M=\sym(2N-I)$ proves \eqref{matrix}.
\end{proof}

\vskip 25pt
\section{\bf A functional form of Dar's inequality}\label{functional}
\vskip 5pt
In this section we prove the following functional inequality and characterize
the equality cases. Theorems~\ref{thm:volume} and~\ref{thm:optimized}
will follow in Section~\ref{geometry}.

Recall from \eqref{Z-def} that for a potential $V$,
\[
 \Z(V)=\inf_{\xi\in\R^n}\int_{\R^n}\e^{\xi\cdot x-V(x)}\dd x.
\]
Fix $0<r<1$ and write $s=1+r$ and $c=1-r$.

\begin{theorem}
Let $F,A$ be potentials on $\Omega_1$, $G,B$ on $\Omega_2$ and $H$ on
$\Omega_1+\Omega_2$.\label{functional-thm}\label{functional-eq}
Suppose that
\begin{equation}\label{constraint}
 sH(x+y)\leqslant F(x)+G(y)\qquad\text{for }x\in\Omega_1,\; y\in\Omega_2.
\end{equation}
If $\Z(H),\Z(A+B)<\infty$, then
\begin{equation}\label{main}
 \Z(H)^s\Z(A+B)^c\geqslant
 \left(\frac{s^s}{r^r}\right)^n\Z(F+cA)\Z(G+cB)
\end{equation}
with equality if and only if there are complementary subspaces $E_1,E_2$
of $\R^n$ such that, after adding affine functions to $A$ and $B$,
\begin{equation}\label{scaled}
 (F+cA)(rx_1+x_2)=(G+cB)(x_1+rx_2)=H(sx)=(A+B)(rx)
\end{equation}
for every $x=x_1+x_2$ with $x_i\in E_i$.
\end{theorem}

\subsection{Minimizers and variations}\label{minimum}
We first check that the right-hand side of \eqref{main} is finite.
Taking $y=0$ in \eqref{constraint} and using the convexity of $rH+cA$, we obtain
\[
 F+cA\geqslant H+\big(rH+cA-G(0)\big)\geqslant H+\ell
\]
for some affine function $\ell$. Hence, by \eqref{affine-tilt},
\[
 \Z(F+cA)\leqslant\Z(H+\ell)=\e^{-\ell(0)}\Z(H)<\infty.
\]
Similarly, $\Z(G+cB)<\infty$.

We may therefore define
\begin{equation}\label{deficit}
 \D:=s\log\Z(H)+c\log\Z(A+B)-\log\Z(F+cA)-\log\Z(G+cB).
\end{equation}
Then \eqref{main} is equivalent to $\D\geqslant n(s\log s-r\log r)$.

To study minimizers of $\D$, we introduce four centered random vectors
$T\sim\mu_{V_T}$, where
\[
 \begin{array}{c|cccc}
 T&X&Y&Z&W\\ \hline
 V_T&F+cA&G+cB&H&A+B\\
 \dom V_T&\Omega_1&\Omega_2&\Omega_1+\Omega_2&\Omega_1\cap\Omega_2.
 \end{array}
\]
Let $p_T$ denote the density of $T$. We write $\Z_T=\Z(V_T)$ and $\xi_T=\xi_{V_T}$.

For an invertible matrix $D$ and affine functions $\ell_1,\ell_2$, \eqref{constraint} and $\D$ are invariant under
\[
 V\longmapsto V\circ D^{-1}\quad(V\in\{F,G,H,A,B\}),\qquad
 (A,B)\longmapsto(A+\ell_1,B+\ell_2).
\]
It follows from Section~\ref{prelim} and \eqref{deficit} that under the first transformation
\[
 T\mapsto DT,\qquad \Z_T\mapsto|\det D|\,\Z_T,\qquad
 \D\mapsto\D+(s+c-2)\log|\det D|=\D.
\]
By \eqref{affine-tilt}, the second transformation leaves $\D$ and all four laws unchanged.

\begin{lemma}\label{attainment}
There exist potentials $F,G,H,A,B$ as in Theorem~\ref{functional-thm} such that
\[
 \D(F,G,H,A,B)=\inf\D.
\]
\end{lemma}

\begin{proof}
For $\Omega_1=\Omega_2=\intr\Ball$ and zero potentials,
$\Z_X=\Z_Y=\Z_W=2^{-n}\Z_Z=|\Ball|$.
Hence, by \eqref{deficit}, we may choose a minimizing sequence
$(F_j,G_j,H_j,A_j,B_j)$ such that
\[
 \D_j:=\D(F_j,G_j,H_j,A_j,B_j)\longrightarrow\inf\D,\qquad
 \D_j\leqslant ns\log 2\quad\text{for all }j.
\]

For $T=X,Y$, let $T_j\sim\mu_{V_{T,j}}$ and $\Sigma_{T,j}=\cov(T_j)$, where
$V_{X,j}=F_j+cA_j$ and $V_{Y,j}=G_j+cB_j$.
For each $j$, set $D_j=(\Sigma_{X,j}+\Sigma_{Y,j})^{-\frac{1}{2}}$
and choose $a_j,b_j\in\R^n$ such that
\[
 A_j(x)\geqslant A_j(0)+a_j\cdot x,\qquad
 B_j(x)\geqslant B_j(0)+b_j\cdot x.
\]
Under the substitutions
\begin{align*}
 V_j(x)&\mapsto V_j(D_j^{-1}x),\qquad V_j\in\{F_j,G_j,H_j\},\\
 A_j(x)&\mapsto A_j(D_j^{-1}x)-A_j(0)-a_j\cdot D_j^{-1}x,\\
 B_j(x)&\mapsto B_j(D_j^{-1}x)-B_j(0)-b_j\cdot D_j^{-1}x,
\end{align*}
\eqref{constraint} and $\D_j$ are preserved, and $T_j\mapsto D_jT_j$
by the change of variables $x=D_jy$ and~\eqref{affine-tilt}. Since
\[
 \cov(D_jX_j)+\cov(D_jY_j)
 =D_j(\Sigma_{X,j}+\Sigma_{Y,j})D_j^\T=I,
\]
we may assume that
\[
 \Sigma_{X,j}+\Sigma_{Y,j}=I,\qquad
 A_j(0)=\min A_j=0,\qquad B_j(0)=\min B_j=0.
\]

By \eqref{constraint}, $\delta_j:=F_j(0)+G_j(0)-sH_j(0)\geqslant0$.
For any linear function $\ell_j$, the substitutions
\begin{align*}
 F_j&\mapsto F_j-F_j(0)-\ell_j,\\
 G_j&\mapsto G_j-G_j(0)-\ell_j,\\
 sH_j&\mapsto sH_j-F_j(0)-G_j(0)-\ell_j
\end{align*}
leave $F_j(x)+G_j(y)-sH_j(x+y)$ unchanged and, by \eqref{affine-tilt},
preserve $\D_j$ and all four laws.
Choose $\ell_j$ such that $sH_j\geqslant sH_j(0)+\ell_j$.
After the above substitutions, $F_j(0)=G_j(0)=0$.
Hence, by \eqref{constraint} with $x=0$ or $y=0$,
\[
 F_j,G_j\geqslant sH_j\geqslant sH_j(0)=-\delta_j.
\]

\proofstep{1}
Estimate $\Z_{T,j}$ in terms of $\det\Sigma_{T,j}$ for $T=X,Y$.

Since $V_{T,j}(0)=0$, it follows from \eqref{tilt} that $\Z_{T,j}p_{T,j}(0)=1$.
Applying \cite[Theorem~2]{KS} to the isotropic random vector
$\Sigma_{T,j}^{-\frac{1}{2}}T_j$, we obtain
\begin{equation}\label{local-density}
 \frac{1}{C}\leqslant(\det\Sigma_{T,j})^{\frac{1}{2}}p_{T,j}(x)\leqslant C
 \qquad\text{for a.e. }x\in 2\rho\Sigma_{T,j}^{\frac{1}{2}}\Ball,
\end{equation}
where $\rho=\rho(n)>0$ and $C>0$ depends only on $n$ and $r$.
The lower bound implies
$2\rho\Sigma_{T,j}^{\frac{1}{2}}\Ball\subseteq\overline{\dom V_{T,j}}$.
Since $\dom V_{T,j}$ is open and convex, 
\[
 \rho\Sigma_{T,j}^{\frac{1}{2}}\Ball
 \subseteq\intr\big(2\rho\Sigma_{T,j}^{\frac{1}{2}}\Ball\big)
 \subseteq\intr\overline{\dom V_{T,j}}=\dom V_{T,j}.
\]
Since the  function $V_{T,j}$ is convex and continuous on its open domain,
 $p_{T,j}$ is continuous there by~\eqref{tilt}.
Thus the bounds in~\eqref{local-density} hold for every
$x\in\rho\Sigma_{T,j}^{\frac{1}{2}}\Ball$.

By convexity, $\bar V(x):=\frac{1}{2}(V(x)+V(-x))\geqslant V(0)$.
From \eqref{tilt} and \eqref{local-density} we obtain
\begin{align}
 \log\Z_{T,j}&=-\log p_{T,j}(0)=\frac{1}{2}\log\det\Sigma_{T,j}+O(1),\label{input-mass}\\
 \overline{V_{T,j}}(x)&=\frac{1}{2}\log\frac{p_{T,j}(0)^2}{p_{T,j}(x)p_{T,j}(-x)}
 \leqslant C\qquad\text{for }x\in\rho\Sigma_{T,j}^{\frac{1}{2}}\Ball.\notag
\end{align}
Hence
\begin{equation}\label{potential-bounds}
 0\leqslant\bar F_j,\bar A_j\leqslant C\quad\text{on }\rho\Sigma_{X,j}^{\frac{1}{2}}\Ball,\quad\text{and}\quad 0\leqslant\bar G_j,\bar B_j\leqslant C\quad\text{on }\rho\Sigma_{Y,j}^{\frac{1}{2}}\Ball.
\end{equation}

\proofstep{2}
Estimate $\Z_{W,j}$ and $\Z_{Z,j}$ to bound $\D_j$ from below.

For any origin-symmetric ellipsoid $E\subseteq\dom V$,
the arithmetic--geometric mean inequality applied at $x$ and $-x$ yields
\begin{equation}\label{ellipsoid-bound}
 \Z(V)\geqslant\inf_{\xi\in\R^n}\int_E\e^{\xi\cdot x-V(x)}\dd x
 \geqslant\int_E\e^{-\bar V(x)}\dd x
 \geqslant |E|\e^{-\sup_E\bar V}.
\end{equation}

Since $\Sigma_{X,j}+\Sigma_{Y,j}=I$, we have
\[
 \Sigma_{X,j}\Sigma_{Y,j}=\Sigma_{T,j}-\Sigma_{T,j}^2
 \leqslant\Sigma_{T,j}\qquad\text{for }T=X,Y.
\]
Hence
\[
 \rho(\Sigma_{X,j}\Sigma_{Y,j})^{\frac{1}{2}}\Ball
 \subseteq\rho\Sigma_{X,j}^{\frac{1}{2}}\Ball
 \cap\rho\Sigma_{Y,j}^{\frac{1}{2}}\Ball.
\]
Applying~\eqref{ellipsoid-bound} with $V=A_j+B_j$ and $E=\rho(\Sigma_{X,j}\Sigma_{Y,j})^{\frac{1}{2}}\Ball$
and using~\eqref{potential-bounds}, we obtain
\begin{equation}\label{mass-W-lower}
 \log\Z_{W,j}\geqslant\log|E|-\sup_{E}(\bar A_j+\bar B_j)
 \geqslant\frac{1}{2}\log\det(\Sigma_{X,j}\Sigma_{Y,j})-C.
\end{equation}

For $|z|\leqslant\rho$, write $z=x_j+y_j$, where
\[
 x_j=\Sigma_{X,j}z\in\rho\Sigma_{X,j}^{\frac{1}{2}}\Ball,\qquad
 y_j=\Sigma_{Y,j}z\in\rho\Sigma_{Y,j}^{\frac{1}{2}}\Ball.
\]
By the convexity of $H_j$, $sH_j(0)=-\delta_j$,
\eqref{constraint} and~\eqref{potential-bounds}, we have
\[
 2s\bar H_j\Big(\frac{z}{2}\Big)+\delta_j\leqslant s\bar H_j(z)
 \leqslant \bar F_j(x_j)+\bar G_j(y_j)\leqslant C.
\]
Taking $V=H_j$ and $E=\frac{\rho}{2}\Ball$ in~\eqref{ellipsoid-bound} yields
\begin{equation}\label{mass-Z-lower}
 s\log\Z_{Z,j}\geqslant\frac{\delta_j}{2}-C.
\end{equation}
Substituting~\eqref{input-mass}, \eqref{mass-W-lower} and~\eqref{mass-Z-lower}
into~\eqref{deficit} and using $1-c=r$, we obtain
\begin{equation}\label{coercive}
 \D_j\geqslant\frac{\delta_j}{2}-\frac{r}{2}\log\det(\Sigma_{X,j}\Sigma_{Y,j})-C.
\end{equation}

Since $\delta_j\geqslant0$ and $0<\Sigma_{X,j},\Sigma_{Y,j}<I$, it follows from
\eqref{coercive} that $\inf\D>-\infty$.
Since $\D_j\leqslant ns\log 2$, we also have
\begin{equation}\label{covariance-bounds}
 \delta_j\leqslant C,\qquad
 \Sigma_{X,j},\Sigma_{Y,j}\geqslant\det(\Sigma_{X,j}\Sigma_{Y,j})I\geqslant C^{-1}I.
\end{equation}
Combining~\eqref{covariance-bounds} with~\eqref{input-mass},
\eqref{mass-W-lower} and~\eqref{mass-Z-lower}, we obtain
\[
 |\log\Z_{X,j}|+|\log\Z_{Y,j}|\leqslant C,\qquad
 \log\Z_{Z,j},\log\Z_{W,j}\geqslant-C.
\]
The upper bounds for $\log\Z_{Z,j}$ and $\log\Z_{W,j}$ now follow from \eqref{deficit}.

\proofstep{3}
Construct the limiting domains and potentials.

By~\eqref{covariance-bounds}, there exists $a>0$ such that
\[
 a\Ball\subseteq\rho\Sigma_{X,j}^{\frac{1}{2}}\Ball
 \cap\rho\Sigma_{Y,j}^{\frac{1}{2}}\Ball\qquad\text{for all }j.
\]
Hence, for $V_j\in\{F_j,G_j,H_j,A_j,B_j\}$,
\[
 V_j\geqslant-C\quad\text{on }\R^n,\qquad
 V_j(x)=2\bar V_j(x)-V_j(-x)\leqslant C\quad\text{for }x\in a\Ball.
\]
Since $a\Ball$ is symmetric and $\cosh t\geqslant\frac{1}{2}t^2$, we have
\[
 C\geqslant\Z_{T,j}\geqslant\e^{-C}\int_{a\Ball}\cosh(\xi_{T,j}\cdot x)\dd x
 \geqslant C^{-1}|\xi_{T,j}|^2\qquad\text{for }T=X,Y,Z,W.
\]

By a diagonal argument, we may assume that $\xi_{T,j}\to\eta_T$ for each $T$
and that all five potentials converge in $[-C,+\infty]$ at every $q\in\mathbb Q^n$.
For $T=X,Y$, let
\begin{equation}\label{finite-limsup}
 U_T=\{x:\limsup_{j\to\infty}V_{T,j}(x)<\infty\},\qquad
 \Omega_1=\intr U_X,\quad \Omega_2=\intr U_Y.
\end{equation}
The sequences $V_{X,j}=F_j+cA_j$ and $V_{Y,j}=G_j+cB_j$ therefore
converge in $\R\cup\{+\infty\}$ at every $q\in\mathbb Q^n$.
By~\eqref{finite-limsup},
\begin{equation}\label{rational-divergence}
 \lim_{j\to\infty}V_{T,j}(q)=\limsup_{j\to\infty}V_{T,j}(q)=+\infty
 \qquad\text{for }q\in\mathbb Q^n\setminus U_T.
\end{equation}
Since $U_X$ and $U_Y$ are convex and contain $a\Ball$, we have
$U_X\subseteq\overline{\Omega}_1$ and $U_Y\subseteq\overline{\Omega}_2$.

Let $Q\subseteq\Omega_1$ be a closed cube with vertices $v_1,\ldots,v_{2^n}$.
Since $V_{X,j}$ is convex and $v_k\in U_X$ for every $k$, we have
\[
 \sup_Q V_{X,j}=\max_{1\leqslant k\leqslant 2^n}V_{X,j}(v_k)=O(1).
\]
For $x\notin\overline{\Omega}_1$, choose a rational point
$q\in\operatorname{conv}(\{x\}\cup a\Ball)\setminus\overline{\Omega}_1$.
By the convexity of $V_{X,j}$ and its uniform upper bound on $a\Ball$,
\[
 V_{X,j}(q)\leqslant\max\{V_{X,j}(x),C\}.
\]
Since $q\notin\overline{\Omega}_1$ and $U_X\subseteq\overline{\Omega}_1$,
\eqref{rational-divergence} gives $V_{X,j}(q)\to+\infty$.
It follows that $V_{X,j}(x)\to+\infty$.
The same argument applies to $V_{Y,j}$.

For $x\in\Omega_1$ and $y\in\Omega_2$, take closed cubes
$Q_1\subseteq\Omega_1$ and $Q_2\subseteq\Omega_2$ centered at $x$ and $y$,
respectively. Then $x+y\in\intr(Q_1+Q_2)$.
Since $F_j,G_j,H_j\geqslant-C$ and $A_j,B_j\geqslant0$, it follows from
$V_{X,j}=F_j+cA_j$, $V_{Y,j}=G_j+cB_j$ and~\eqref{constraint} that
\begin{align*}
 \max\Big\{\sup_{Q_1}F_j,c\sup_{Q_1}A_j\Big\}
 &\leqslant C+\sup_{Q_1}V_{X,j}=O(1),\\
 \max\Big\{\sup_{Q_2}G_j,c\sup_{Q_2}B_j\Big\}
 &\leqslant C+\sup_{Q_2}V_{Y,j}=O(1),\\
 s\sup_{Q_1+Q_2}H_j
 &\leqslant\sup_{Q_1}F_j+\sup_{Q_2}G_j=O(1).
\end{align*}

Since $F_j,A_j$ are uniformly bounded on $Q_1$ for all sufficiently large $j$,
their limits at every $q\in Q_1\cap\mathbb Q^n$ are finite.
The same holds for $G_j,B_j$ on $Q_2$ and $H_j$ on $Q_1+Q_2$.
Applying~\cite[Theorem~10.8]{Rock} to these convex functions on
$\intr Q_1$, $\intr Q_2$ and $\intr(Q_1+Q_2)$, respectively, we obtain
\begin{align*}
 (F_j,A_j)&\xrightarrow{\text{locally uniformly}}(F,A)\quad\text{on }\Omega_1,\\
 (G_j,B_j)&\xrightarrow{\text{locally uniformly}}(G,B)\quad\text{on }\Omega_2,\\
 H_j&\xrightarrow{\text{locally uniformly}}H\quad\text{on }\Omega_1+\Omega_2,
\end{align*}
and $F,A,G,B,H$ are convex.
Letting $j\to\infty$ in~\eqref{constraint} gives
\[
 sH(x+y)\leqslant F(x)+G(y)\qquad\text{for }x\in\Omega_1,\;y\in\Omega_2.
\]
We extend each of $F,A,G,B,H$ by $+\infty$ outside its domain.

\proofstep{4}
Show that $\D$ attains its minimum at $(F,G,H,A,B)$.

For $T=X,Y,Z,W$, Step~3 implies that
$\xi_{T,j}\cdot x-V_{T,j}(x)\to\eta_T\cdot x-V_T(x)$ on $\dom V_T$.
By Fatou's lemma and Step~2,
\[
 \Z(V_T)\leqslant\int_{\dom V_T}\e^{\eta_T\cdot x-V_T(x)}\dd x
 \leqslant\liminf_{j\to\infty}\Z_{T,j}<\infty.
\]
Thus $\D(F,G,H,A,B)$ is well defined.

For $T=X,Y$, Step~3 shows that the exponents converge on
$\R^n\setminus\partial(\dom V_T)$, and hence almost everywhere in $\R^n$.
Since $p_{T,j}\geqslant C^{-1}$ on $a\Ball$ by~\eqref{local-density},
Lemma~\ref{tail-estimate} and Step~2~imply
\[
 \e^{\xi_{T,j}\cdot x-V_{T,j}(x)}
 =\Z_{T,j}p_{T,j}(x)\leqslant C\e^{-\gamma|x|}.
\]
Applying dominated convergence to the mass and first moment, we obtain
\[
 \Z_{T,j}\longrightarrow L_{V_T}(\eta_T),\qquad
 \nabla L_{V_T}(\eta_T)
 =\lim_{j\to\infty}\nabla L_{V_{T,j}}(\xi_{T,j})=0.
\]
By Section~\ref{prelim}, $\eta_T=\xi_{V_T}$, and hence $\Z_{T,j}\to\Z(V_T)$.

It now follows from \eqref{deficit} that
\[
 \inf\D\leqslant\D(F,G,H,A,B)\leqslant\liminf_{j\to\infty}\D_j=\inf\D.
 \qedhere
\]
\end{proof}

Fix an arbitrary minimizer $(F,G,H,A,B)$ of $\D$ and let $X,Y,Z,W$ be the
corresponding centered random vectors.

\begin{lemma}\label{variations}
Let $f,g,\varphi:\R^n\to\R$ be convex functions of at most quadratic growth. Then
\begin{equation}\label{first}
 \E\varphi(W)\leqslant\min\{\E\varphi(X),\E\varphi(Y)\}.
\end{equation}
If $\varphi(x+y)\leqslant f(x)+g(y)$ for $x\in\Omega_1$ and $y\in\Omega_2$, then
\begin{equation}\label{second}
 \E\varphi(Z)\leqslant\E f(X)+\E g(Y).
\end{equation}
Moreover,
\begin{equation}\label{scale}
 s\E H(Z)=\E F(X)+\E G(Y).
\end{equation}
\end{lemma}

\begin{proof}
For $t\geqslant0$, the substitution $A\mapsto A+t\varphi$ leaves \eqref{constraint} unchanged.
Hence, by minimality and \eqref{residual},
\[
 0\leqslant\D'(0+)=c\big(\E\varphi(X)-\E\varphi(W)\big).
\]
The same argument with $B$ in place of $A$ proves \eqref{first}.

For \eqref{second}, add $t(f,g,\varphi)$ to $(F,G,sH)$. Since
\eqref{constraint} still holds for $t\geqslant0$,
\[
 0\leqslant\D'(0+)=\E f(X)+\E g(Y)-\E\varphi(Z).
\]

Finally, for $|t|<1$, the functions $(1+t)F$, $(1+t)G$ and $(1+t)H$
are convex and satisfy \eqref{constraint}. By minimality and \eqref{residual},
\[
 0=\D'(0)=\E F(X)+\E G(Y)-s\E H(Z).
 \qedhere
\]
\end{proof}

For $u\in\mathbb C^n$, let $\varphi(x)=|u^*x|^2$.
Since $\varphi(x+y)\leqslant(1+t)\varphi(x)+(1+t^{-1})\varphi(y)$
for $t>0$, it follows from \eqref{second} that
\[
 \Sigma_Z[u]\leqslant(1+t)\Sigma_X[u]+(1+t^{-1})\Sigma_Y[u].
\]
Taking the infimum over $t>0$ and using \eqref{first}, we obtain
\begin{equation}\label{covariances}
 \Sigma_W\leqslant\Sigma_X,\quad \Sigma_W\leqslant\Sigma_Y,\qquad
 \sqrt{\Sigma_Z[u]}\leqslant\sqrt{\Sigma_X[u]}+\sqrt{\Sigma_Y[u]}.
\end{equation}

\subsection{From translations to an orthogonal projection}\label{translation}
The last inequality in \eqref{covariances} bounds $\Sigma_Z[u]$ from above.
To bound it from below, we translate the two inputs independently.
By the invariance of $\D$, we may assume that $\Sigma_W=I$.

\begin{lemma}\label{contraction-lem}
There exists a matrix $N\in\R^{n\times n}$ satisfying \eqref{matrix} such that
for all $u,v\in\mathbb C^n$,
\begin{equation}\label{contraction}
 \Sigma_X[u+Nv]+\Sigma_Y[u+(I-N)v]\leqslant\frac{\Sigma_Z[u]}{s}+\frac{|v|^2}{c}.
\end{equation}
\end{lemma}

\begin{proof}
	We divide the proof into four steps.
	
\proofstep{1}
For sufficiently small $a,b\in\R^n$ and arbitrary $\zeta\in\R^n$, let
\begin{align*}
 J(a,b,\zeta)&=\log\int\e^{(\xi_W+\zeta)\cdot w-A(w+a)-B(w+b)}\dd w,\\
 \mathcal T(a,b)&=s\log\Z(H(\,\cdot+a+b))\\
 &\quad-\log\Z((F+cA)(\,\cdot+a))-\log\Z((G+cB)(\,\cdot+b)).
\end{align*}
We show that $\mathcal T(a,b)+cJ(a,b,\zeta)$ has a local minimum at the origin.

We may assume that $J(a,b,\zeta)<\infty$.
Observe that $0\in(\Omega_1-a)\cap(\Omega_2-b)$.
For $x\in\Omega_1-a$ and $y\in\Omega_2-b$, \eqref{constraint} implies
\[
 sH(x+y+a+b)\leqslant F(x+a)+G(y+b).
\]
The proof of Lemma~\ref{derivative} with $f=0$ and $ta$ replaced by
$u\in\R^n$ shows that each term in $\mathcal T$ is $C^2$ near the origin.
It follows from \eqref{Z-def}, \eqref{deficit} and minimality that
\begin{align*}
 \mathcal T(0,0)+cJ(0,0,0)=\D
 &\leqslant\mathcal T(a,b)+c\inf_{\zeta'\in\R^n}J(a,b,\zeta')\\
 &\leqslant\mathcal T(a,b)+cJ(a,b,\zeta).
\end{align*}

\proofstep{2}
We construct $C^2$ functions $J_k$ on a common neighborhood of $0$ such that
\[
 h_k\to h=(a,b,\zeta)\quad\Longrightarrow\quad
 D_\zeta^j J_k(h_k)\to D_\zeta^j J(h)\qquad\text{for }j=0,1,2.
\]

Let $\eta$ be the standard Gaussian measure on $\R^n$.
For $k\geqslant1$, define $A_k$ and $B_k$ by
\[
 \e^{-V_k(x)}=\int_{\R^n}\e^{-V(x+\frac{y}{k})}\dd\eta(y)
 \qquad\text{for }V\in\{A,B\}.
\]
We obtain $J_k$ from $J$ by replacing $(A,B)$ with $(A_k,B_k)$ and keeping $\xi_W$ fixed.

By Pr\'ekopa's theorem \cite[Theorem~6]{Pr}, $V_k$ is convex.
To bound $D^2V_k$ from above, we substitute $z=y+kx$ and obtain
\[
 \frac{k^2}{2}|x|^2-V_k(x)
 =\log\int_{\R^n}\e^{kx\cdot z-V(\frac{z}{k})}\dd\eta(z).
\]
Since $V$ has an affine lower bound, the right-hand side is smooth.
By H\"older's inequality, it is also convex in $x$, and hence
$0\leqslant D^2V_k\leqslant k^2 I$.

We next derive a uniform exponential bound for the integrand defining
$\e^{J_k(h)}$. By \eqref{tilt}, $\inf_{\rho\Ball}p_W>0$ for some $\rho>0$.
It follows from Lemma~\ref{tail-estimate} that for some $\gamma,C>0$,
\[
 A(w)+B(w)\geqslant\xi_W\cdot w+\gamma|w|-C\quad\text{for }w\in\R^n,
 \qquad A,B\leqslant C\quad\text{on }\rho\Ball.
\]
For $|a|,|b|\leqslant\rho$ and $y,y'\in\R^n$, write
\[
 a'=a+\frac{y}{k},\qquad b'=b+\frac{y'}{k},\qquad
 \kappa=1+\frac{|y|+|y'|}{\rho}.
\]
Since $-\frac{a'}{\kappa}\in\rho\Ball$, the convexity of $A$ gives
\[
 (1+\kappa)A\Big(\frac{w}{1+\kappa}\Big)
 \leqslant A(w+a')+\kappa A\Big(-\frac{a'}{\kappa}\Big)
 \leqslant A(w+a')+C\kappa.
\]
The same argument applies to $B$. Thus, for $|\zeta|\leqslant\frac{\gamma}{2}$,
the lower bound for $A+B$ yields
\begin{equation}\label{tail}
 \begin{aligned}
 A(w+a')+B(w+b')
 &\geqslant (1+\kappa)(A+B)\Big(\frac{w}{1+\kappa}\Big)-2C\kappa\\
 &\geqslant (\xi_W+\zeta)\cdot w+\frac{\gamma}{2}|w|-C'(1+|y|+|y'|).
 \end{aligned}
\end{equation}

Taking $y=y'=0$ in \eqref{tail} yields $J(h)<\infty$.
By the definition of $V_k$,
\[
 \e^{(\xi_W+\zeta)\cdot w-A_k(w+a)-B_k(w+b)}
 \leqslant \e^{C'-\frac{\gamma}{2}|w|}
 \Big(\int\e^{C'|y|}\dd\eta(y)\Big)^2
 \leqslant C\e^{-\frac{\gamma}{2}|w|}.
\]
Since $A_k$ and $B_k$ have bounded Hessians, the first two $h$-derivatives
of the integrand are bounded by $C_k(1+|w|^2)\e^{-\frac{\gamma}{2}|w|}$.
Hence $J_k\in C^2$.

Now let $h_k\to h$. Since $\e^{-A}$ and $\e^{-B}$ are continuous almost
everywhere, \eqref{tail} allows us to apply dominated convergence in
$(w,y,y')$ with the factors $1,w,ww^\T$. Thus
\[
 D_\zeta^j(\e^{J_k})(h_k)\longrightarrow D_\zeta^j(\e^J)(h)
 \qquad\text{for }j=0,1,2.
\]
Since $\e^{J(h)}>0$, the chain rule yields the desired convergence.

\proofstep{3}
On a sufficiently small closed ball about the origin,
let $h_k=(a_k,b_k,\zeta_k)$ minimize
\[
 \Phi_k(h)=\mathcal T(a,b)+cJ_k(h)+\big(|a|^2+|b|^2\big)^2.
\]
We show that $h_k\to0$ and $(J_k)_{a\zeta}(h_k)=O(1)$ as $k\to\infty$.

Suppose that $h_k\to h=(a,b,\zeta)$ along a subsequence.
Passing to the limit in ${\Phi_k(h_k)\leqslant\Phi_k(0)}$ and using
Steps~1 and~2, we obtain
\[
 \D\leqslant\mathcal T(a,b)+cJ(h)
 \leqslant\D-\big(|a|^2+|b|^2\big)^2.
\]
Thus $a=b=0$ and $J(0,0,\zeta)=J(0,0,0)$, and hence $\zeta=0$ by the
uniqueness of $\xi_W$. By compactness, $h_k\to0$.
For large $k$, $h_k$ is therefore an interior minimizer of $\Phi_k$,
with $\nabla\Phi_k(h_k)=0$ and $D^2\Phi_k(h_k)\geqslant0$.

Let $W_k$ have density proportional to
$\e^{(\xi_W+\zeta_k)\cdot w-A_k(w+a_k)-B_k(w+b_k)}$.
Differentiating $J_k$ with respect to $\zeta$ and using Step~2, we obtain
\begin{equation}\label{J-covariance}
 \begin{aligned}
 \E W_k&=\nabla_\zeta J_k(h_k)=\frac{1}{c}\nabla_\zeta\Phi_k(h_k)=0,\\
 \Sigma_k:=\cov(W_k)&=(J_k)_{\zeta\zeta}(h_k)\to J_{\zeta\zeta}(0)=\Sigma_W=I.
 \end{aligned}
\end{equation}
Since $\E W_k=0$, the calculation following \eqref{eq1} yields
\begin{equation}\label{J-mixed}
 \begin{aligned}
 -(J_k)_{a\zeta}(h_k)&=\E[\nabla A_k(W_k+a_k)W_k^\T]=:N_k,\\
 -(J_k)_{b\zeta}(h_k)&=\E[\nabla B_k(W_k+b_k)W_k^\T]=I-N_k.
 \end{aligned}
\end{equation}
Finally, by Pr\'ekopa's theorem \cite[Theorem~6]{Pr}, the map
$(a,b)\mapsto J_k(a,b,\zeta_k)$ is concave, and hence
\begin{equation}\label{J-concavity}
 D^2_{(a,b)}J_k(h_k)\leqslant0.
\end{equation}

Fix $x,y,v\in\R^n$ and write $d=(x,y,\frac{v}{c})$.
Since $h_k\to0$, we use~\eqref{residual} with $f=0$ together with
\eqref{J-covariance}, \eqref{J-mixed} and~\eqref{J-concavity} to obtain
\begin{equation}\label{mixed}
 \begin{aligned}
 0\leqslant D^2\Phi_k(h_k)[d]
 &=D^2\mathcal T(a_k,b_k)[(x,y)]+cD^2J_k(h_k)[d]+O(|a_k|^2+|b_k|^2)\\
 &\leqslant\Sigma_X^{-1}[x]+\Sigma_Y^{-1}[y]-s\Sigma_Z^{-1}[x+y]\\
 &\quad-2x\cdot N_kv-2y\cdot(I-N_k)v+\frac{|v|^2}{c}+o(1).
 \end{aligned}
\end{equation}

Taking $x=e_i$, $y=0$ and $v=\pm e_j$ in \eqref{mixed} bounds each
entry of $N_k$ uniformly in $k$. Passing to a subsequence, we may assume that $N_k\to N$.

\proofstep{4}
To prove \eqref{contraction}, fix $u,v\in\R^n$. For $x,y\in\R^n$, the right-hand
side of \eqref{mixed} has a nonnegative limit. Adding $2u\cdot(x+y)$
to both sides of the resulting inequality, we obtain
\[
 \begin{aligned}
 &2x\cdot(u+Nv)-\Sigma_X^{-1}[x]+2y\cdot(u+(I-N)v)-\Sigma_Y^{-1}[y]\\
 &\qquad\leqslant 2u\cdot(x+y)-s\Sigma_Z^{-1}[x+y]+\frac{|v|^2}{c}
 \leqslant \frac{\Sigma_Z[u]}{s}+\frac{|v|^2}{c},
 \end{aligned}
\]
where the last inequality follows by completing the square in $x+y$.
Maximizing the left-hand side over $x,y\in\R^n$, we obtain
\eqref{contraction} for real $u,v$. For complex $u,v$, we add the
inequalities for $(\re u,\re v)$ and $(\operatorname{Im}u,\operatorname{Im}v)$.

Finally, we absorb the linear term
$-(\xi_W+\zeta_k)\cdot w$ into $B_k(w+b_k)$ and apply
Theorem~\ref{matrix-thm} to the isotropic vector $\Sigma_k^{-\frac{1}{2}}W_k$.
By the chain rule, the corresponding matrix is
\[
 \E\big[\Sigma_k^{\frac{1}{2}}\nabla A_k(W_k+a_k)
        (\Sigma_k^{-\frac{1}{2}}W_k)^\T\big]
 =\Sigma_k^{\frac{1}{2}}N_k\Sigma_k^{-\frac{1}{2}}.
\]
Since $\Sigma_k\to I$ and $N_k\to N$, we conclude that $N$ satisfies
\eqref{matrix}.
\end{proof}

We next show that $N$ is an orthogonal projection.
By Schur's theorem, there is a unitary matrix $U$ such that
$\widetilde N=U^*NU$ is upper triangular with diagonal entries
$\lambda_1,\ldots,\lambda_n$.
Since $U^*\sym(2N-I)U=\widetilde N+\widetilde N^*-I$, it follows from \eqref{matrix} that
\begin{equation}\label{schur}
 \sum_{i=1}^n(2\re\lambda_i-1)^2+2\sum_{i<j}|\widetilde N_{ij}|^2
 =\|\sym(2N-I)\|^2\leqslant n.
\end{equation}
It suffices to show that $\lambda_i\in\{0,1\}$ whenever
$0\leqslant\re\lambda_i\leqslant1$.
Indeed, in that case $(2\re\lambda_i-1)^2\geqslant1$ for every $i$,
with equality only if $\lambda_i\in\{0,1\}$.
By \eqref{schur}, equality holds for every $i$ and $\widetilde N$ is diagonal.

\begin{lemma}\label{spectrum}
Suppose $Ne=\lambda e$, where $e\in\mathbb C^n$ is a unit vector and
$0\leqslant\re\lambda\leqslant1$.
Then $\sqrt{\Sigma_Z[e]}=\sqrt{\Sigma_X[e]}+\sqrt{\Sigma_Y[e]}$ and
\[
 \big(\lambda,\sqrt{\Sigma_X[e]},\sqrt{\Sigma_Y[e]}\big)\in
 \left\{\left(1,1,\frac{1}{r}\right),
         \left(0,\frac{1}{r},1\right),
         \left(\frac{1}{2},1,1\right)\right\}.
\]
\end{lemma}

\begin{proof}
Write $p=\sqrt{\Sigma_X[e]}$ and $q=\sqrt{\Sigma_Y[e]}$.
Since $\Sigma_W=I$, \eqref{covariances} implies that
$p,q\geqslant1$ and $\Sigma_Z[e]\leqslant(p+q)^2$.
Take $u=\frac{s}{p+q}e$ and $v=ce$
in \eqref{contraction}. Since $Ne=\lambda e$, the left-hand side is
$|z_1|^2+|z_2|^2$, where
\[
 z_1=p\left(\frac{s}{p+q}+c\lambda\right),\qquad
 z_2=q\left(\frac{s}{p+q}+c(1-\lambda)\right).
\]

Since $0\leqslant\re\lambda\leqslant1$, we have
\[
 \re(z_1+z_2)=2+c\big[(p-1)\re\lambda+(q-1)(1-\re\lambda)\big]\geqslant2.
\]
Combining this with \eqref{contraction}, we obtain
\[
 \begin{aligned}
 2=s+c&\geqslant\frac{s\Sigma_Z[e]}{(p+q)^2}+c\geqslant |z_1|^2+|z_2|^2\\
 &=|z_1-1|^2+|z_2-1|^2+2\re(z_1+z_2)-2\geqslant2.
 \end{aligned}
\]
Equality holds throughout. Thus $z_1=z_2=1$, and hence $\lambda\in[0,1]$. Moreover,
\[
 \Sigma_Z[e]=(p+q)^2,\qquad \lambda(p-1)=(1-\lambda)(q-1)=0.
\]

If $0<\lambda<1$, then $p=q=1$ and $0=z_1-z_2=c(2\lambda-1)$. Thus $\lambda=\frac{1}{2}$.
If $\lambda=1$, then $p=1$ and $1=z_2=\frac{sq}{1+q}$, whence $q=\frac{1}{r}$.
The case $\lambda=0$ follows by symmetry.
\end{proof}

To rule out $\lambda=\frac{1}{2}$, we construct a variation
with $\D'(0+)=0$ and $\D''(0+)<0$.

\begin{lemma}\label{projection}
The matrix $N$ in Lemma~\ref{contraction-lem} is an orthogonal
projection.
\end{lemma}

\begin{proof}
Suppose that $Ne=\frac{1}{2}e$ for some unit vector $e\in\R^n$.
We may assume that $e=e_1$.
By Lemma~\ref{spectrum} and $\Sigma_W=I$, we have
$\E T_1^2=1$ for $T=X,Y,\frac{Z}{2},W$.

Let $g(x)=|x_1|$. For any affine $\ell\colon\R^n\to\R$ and $\ve\in\R$,
the function $\varphi_\ve=(g+\ve\ell)_+^2$ is convex.
Since $0\leqslant\varphi_\ve-g^2-2\ve g\ell\leqslant\ve^2\ell^2$,
we have, for $T=X,Y,\frac{Z}{2},W$,
\[
 \E\varphi_\ve(T)=1+2\ve\E[g(T)\ell(T)]+O(\ve^2).
\]
Since $2\varphi_\ve(\frac{x+y}{2})\leqslant\varphi_\ve(x)+\varphi_\ve(y)$,
it follows from \eqref{first} and \eqref{second} that
\[
 \E\varphi_\ve(W)\leqslant\E\varphi_\ve(T)\quad\text{for }T=X,Y,\qquad
 2\E\varphi_\ve\Big(\frac{Z}{2}\Big)\leqslant\E\varphi_\ve(X)+\E\varphi_\ve(Y).
\]
The inequalities hold for both signs of $\ve$.
Comparing the linear terms, we see that $\E[g(T)\ell(T)]$ is the same
for all four choices of $T$. Taking $\ell=1,x_1,\ldots,x_n$ in turn, we~may~write
\[
 \mu:=\E g(T),\qquad m_g:=\E[Tg(T)],\qquad
 \sigma^2:=\operatorname{Var}(g(T))=\E T_1^2-\mu^2=1-\mu^2.
\]

For $t\geqslant0$, consider the variation
\[
 (F,G,H,A,B)\longmapsto
 \Big(F+\frac{st}{2}g,\,G+\frac{st}{2}g,\,H+\frac{t}{2}g,\,A+tg,\,B\Big).
\]
Since $0\leqslant g(x+y)\leqslant g(x)+g(y)$, \eqref{constraint}
still holds and all four terms in \eqref{deficit} remain finite.

Substituting $x=2y$ in \eqref{Z-def} and \eqref{tilt}, we obtain
\[
 \Z\Big(H+\frac{t}{2}g\Big)=2^n\Z(H(2\,\cdot)+tg),\qquad
 \frac{Z}{2}\sim\mu_{H(2\,\cdot)}.
\]
For $a\in\R^n$ and small $t\geqslant0$, replace $(x,y)$ by
$(x+ta,y+ta)$ in the above variation. Since this translates
$\frac{x+y}{2}$ by $ta$, we apply \eqref{residual} to all four terms
in \eqref{deficit} with the same $a$ and $f=\alpha g$, where
\[
 \renewcommand{\arraystretch}{1.55}
 \setlength{\arraycolsep}{11pt}
 \begin{array}{c|cccc}
 T & X & Y & \dfrac{Z}{2} & W\\ \hline
 \alpha & \dfrac{s}{2}+c=1+\dfrac{c}{2} & \dfrac{s}{2}=1-\dfrac{c}{2} & 1 & 1
 \end{array}
\]
Since $\E g(T)=\mu$ in each case and $s+c=2$, it follows from
\eqref{residual} and minimality that
\[
 0\leqslant\D'(0+)=(\xi_X+\xi_Y-2s\xi_Z-c\xi_W)\cdot a.
\]
As $a$ is arbitrary, $\D'(0+)=0$.

Since $f=\alpha g$, we have $a+\E[Tf(T)]=a+\alpha m_g$.
To make this vector vanish for $T=\frac{Z}{2},W$, take $a=-m_g$.
Then \eqref{residual} yields
\[
 L''(0+)=\alpha^2\sigma^2-(\alpha-1)^2\Sigma_T^{-1}[m_g]
 \qquad\text{for }T=X,Y,\frac{Z}{2},W.
\]

Since $\D'(0+)=0$, minimality and \eqref{covariances} imply
\[
 \begin{aligned}
 0\leqslant\frac{4\D''(0+)}{c^2}
 &=\Sigma_X^{-1}[m_g]+\Sigma_Y^{-1}[m_g]-2\sigma^2\\
 &\leqslant 2(|m_g|^2-\sigma^2)
 =-2\E\big(g(W)-\mu-m_g\cdot W\big)^2<0.
 \end{aligned}
\]
The last inequality is strict since $g(w)<\mu+m_g\cdot w$ and $p_W(w)>0$
for all $w$ sufficiently close to the origin.
Thus $\frac12$ is not an eigenvalue of $N$.
Lemma~\ref{spectrum} and \eqref{schur} now imply that $N$ is an orthogonal projection.
\end{proof}

\subsection{The extremal potentials}\label{split}
In the following lemma, $X,Y,Z$ correspond to an arbitrary minimizer of $\D$.
We write $\law$ for equality in distribution.

\begin{lemma}\label{young}
If $M_1,M_2$ are symmetric positive definite matrices with $M_1+M_2=I$, then
\begin{equation}\label{young-ineq}
 \E|Z|^2\leqslant\E M_1^{-1}[X]+\E M_2^{-1}[Y]
\end{equation}
with equality if and only if $X\law M_1Z$ and $Y\law M_2Z$.
\end{lemma}

\begin{proof}
For $x,y\in\R^n$, write $z=x+y$ and $u=x-M_1z=M_2z-y$.
Since $0<M_i\leqslant I$, we have $M_i^{-1}\geqslant I$.
Expanding the quadratic forms, we obtain
\begin{equation}\label{square}
 M_1^{-1}[x]+M_2^{-1}[y]-|z|^2
 =M_1^{-1}[u]+M_2^{-1}[u]\geqslant2|u|^2.
\end{equation}
Applying \eqref{second} to the three quadratic forms yields \eqref{young-ineq}.

Suppose equality holds in \eqref{young-ineq}. By symmetry, it suffices
to show that $X\law M_1Z$. Fix $f\in C_c^\infty(\R^n)$. For $t>0$, we have
\[
 t\big|f(M_1z)-f(x)\big|
 \leqslant t\|\nabla f\|_\infty |u|
 \leqslant 2|u|^2+Ct^2,\qquad C=\tfrac18\|\nabla f\|_\infty^2.
\]
Together with \eqref{square}, this implies that
\[
 |z|^2\pm tf(M_1z)\leqslant M_1^{-1}[x]\pm tf(x)+M_2^{-1}[y]+Ct^2.
\]
Since $D^2f$ is bounded, the perturbed functions of $z$ and $x$ remain
convex for sufficiently small $t>0$. Applying \eqref{second} with both signs
and using equality in \eqref{young-ineq}, we obtain
\[
 \big|\E f(M_1Z)-\E f(X)\big|\leqslant Ct.
\]
Letting $t\downarrow0$ proves the claim.

Conversely, suppose $X\law M_1Z$ and $Y\law M_2Z$.
By 
 $M_1+M_2=I$, we have
\begin{align*}
 \E M_1^{-1}[X]+\E M_2^{-1}[Y]
 &=\E M_1^{-1}[M_1Z]+\E M_2^{-1}[M_2Z]=\E (M_1+M_2)[Z]=\E |Z|^2.
\end{align*}
Thus, equality holds in~\eqref{young-ineq}.
\end{proof}

\begin{proof}[Proof of Theorem~\ref{functional-thm}]
By~\eqref{deficit}, to prove~\eqref{main} it suffices to show that
\[
 \min\D=n(s\log s-r\log r).
\]
By Lemma~\ref{attainment}, we may fix an arbitrary minimizer $(F,G,H,A,B)$
of $\D$. Set $D=\Sigma_W^{-\frac{1}{2}}$ and replace each
$V\in\{F,G,H,A,B\}$ by $V\circ D^{-1}$.
By~\eqref{Z-def}, \eqref{tilt} and~\eqref{deficit}, this change of variables
preserves $\D$ and sends $W$ to $DW$.
Since $\cov(DW)=D\Sigma_W D^\T=I$, we may assume that $\Sigma_W=I$.

\proofstep{1}
Determine $\Omega_1$ and $\Omega_2$.

By Lemma~\ref{projection}, $E_1=\operatorname{ran}N$ and $E_2=\ker N$
are orthogonal complements. Let $\Pi_i$ be the orthogonal projection
onto $E_i$ and set
\begin{equation}\label{matrix-split}
 M_1=\frac{r}{s}\Pi_1+\frac{1}{s}\Pi_2,\qquad
 M_2=\frac{1}{s}\Pi_1+\frac{r}{s}\Pi_2.
\end{equation}
Since $s=1+r$ and $\Pi_1+\Pi_2=I$, the matrices $M_1,M_2$ are symmetric
and positive definite with $M_1+M_2=I$.
For every unit vector $e\in E_1\cup E_2$, Lemma~\ref{spectrum}
and~\eqref{matrix-split} give
\[
 \big(\sqrt{\Sigma_X[e]},\sqrt{\Sigma_Y[e]}\big)
 =\begin{cases}
 \big(1,\frac{1}{r}\big) &\text{if }e\in E_1,\\
 \big(\frac{1}{r},1\big) &\text{if }e\in E_2
 \end{cases}
 =\sqrt{\Sigma_Z[e]}\big(M_1[e],M_2[e]\big).
\]
Let $e_1,\ldots,e_n$ be an orthonormal eigenbasis of $N$.
By~\eqref{matrix-split}, we have $M_i e_k=M_i[e_k]e_k$.
By ~\eqref{tilt}, it follows that $X,Y,Z$ are centered. So,
\begin{align*}
 \E M_1^{-1}[X]+\E M_2^{-1}[Y]
 &=\sum_{k=1}^n\left(\frac{\Sigma_X[e_k]}{M_1[e_k]}+
                     \frac{\Sigma_Y[e_k]}{M_2[e_k]}\right)\\
 &=\sum_{k=1}^n\big(M_1[e_k]+M_2[e_k]\big)\Sigma_Z[e_k]=\E|Z|^2.
\end{align*}
Thus equality holds in~\eqref{young-ineq}. By Lemma~\ref{young}, we have
\begin{equation}\label{laws}
 X\law M_1 Z,\qquad Y\law M_2 Z.
\end{equation}

Let $\Omega=\Omega_1+\Omega_2$. For $T=X,Y,Z$, the density
$p_T(x)=\frac{\e^{\xi_T\cdot x-V_T(x)}}{\Z_T}$ is positive precisely
on $\dom V_T$ by \eqref{tilt}. Since $\dom V_T$ is open and convex,
\[
 \intr(\operatorname{supp}\mu_{V_T})
 =\intr\overline{\dom V_T}=\dom V_T.
\]
By \eqref{laws},
\[
 \operatorname{supp}\mu_{V_X}=M_1\operatorname{supp}\mu_{V_Z},\qquad
 \operatorname{supp}\mu_{V_Y}=M_2\operatorname{supp}\mu_{V_Z}.
\]
Taking interiors and using the invertibility of $M_1$ and $M_2$, we obtain
\begin{equation}\label{domain-images}
 \Omega_i=M_i\Omega\quad\text{for }i=1,2,\qquad
 \Omega=\Omega_1+\Omega_2=M_1\Omega+M_2\Omega.
\end{equation}

We claim that
\begin{equation}\label{domain-product}
 \Omega=\Pi_1\Omega+\Pi_2\Omega.
\end{equation}
Since $\Pi_1+\Pi_2=I$, we have $\Omega\subseteq\Pi_1\Omega+\Pi_2\Omega$.
For the reverse inclusion, suppose $z\in(\Pi_1\Omega+\Pi_2\Omega)\setminus\Omega$.
The convexity of $\Omega$ implies that $\Pi_1\Omega+\Pi_2\Omega$
is convex. Since $0\in\Omega$ and $z\notin\Omega$,
\[
 [0,z]\subseteq\Pi_1\Omega+\Pi_2\Omega,\qquad
 [0,z]\cap\partial\Omega\ne\varnothing.
\]
Fix $p\in[0,z]\cap\partial\Omega$ and a unit outer normal $\nu$
to $\overline\Omega$ at $p$.

For distinct $i,j\in\{1,2\}$, by \eqref{domain-images} and continuity,
\[
 p+M_j(\overline\Omega-p)=M_i p+M_j\overline\Omega
 \subseteq\overline\Omega.
\]
By iteration, $p+M_j^k(w-p)\in\overline\Omega$ for $w\in\Omega$ and $k\geqslant1$.
Since $\nu$ is an outer normal at $p$ and
$(sM_j)^k=\Pi_i+r^k\Pi_j\to\Pi_i$ by \eqref{matrix-split}, we have
\begin{equation}\label{normal-projections}
 \nu\cdot\Pi_i(w-p)=\lim_{k\to\infty}s^k\nu\cdot M_j^k(w-p)
 \leqslant0\qquad\text{for }w\in\Omega.
\end{equation}
Adding the two inequalities in \eqref{normal-projections} with $w=x$ and
$w=y$, respectively, we obtain
\[
 \nu\cdot(\Pi_1x+\Pi_2y-p)\leqslant0\qquad\text{for }x,y\in\Omega.
\]
This contradicts the fact that $p$ lies in the open set $\Pi_1\Omega+\Pi_2\Omega$.
This proves~\eqref{domain-product}.

Set $U_i=\frac{r}{s}\Pi_i\Omega$ for $i=1,2$. Each $U_i$ is an open
convex neighborhood of $0$ in $E_i$, so $rU_i\subseteq U_i$.
By~\eqref{matrix-split}, \eqref{domain-images} and~\eqref{domain-product},
\begin{equation}\label{family}
 \begin{aligned}
 \Omega_1&=M_1\Omega=U_1+\frac{1}{r}U_2,\\
 \Omega_2&=M_2\Omega=\frac{1}{r}U_1+U_2,\\
 \Omega_1\cap\Omega_2&=U_1+U_2=\frac{r}{s}\Omega.
 \end{aligned}
\end{equation}

\proofstep{2}
Determine the potentials $F,G,H,A,B$.

By~\eqref{laws} and~\eqref{scale},
\begin{equation}\label{contact-integral}
 \begin{aligned}
 &\int_\Omega\big(F(M_1z)+G(M_2z)-sH(z)\big)p_Z(z)\dd z\\
 &\qquad=\E F(X)+\E G(Y)-s\E H(Z)=0.
 \end{aligned}
\end{equation}
Since $M_1+M_2=I$, \eqref{constraint} and~\eqref{domain-images} give
$F(M_1z)+G(M_2z)\geqslant sH(z)$ for $z\in\Omega$.
The convex functions $F,G,H$ are finite and continuous on
$\Omega_1,\Omega_2,\Omega$, respectively. Since $p_Z>0$ on $\Omega$,
\eqref{contact-integral} yields
\begin{equation}\label{contact}
 F(M_1z)+G(M_2z)=sH(z),\qquad z\in\Omega.
\end{equation}

By~\eqref{laws} and the substitutions $x=M_1z$ and $y=M_2z$,
\begin{equation}\label{density-comparison}
 p_Z(z)=(\det M_1)\,p_X(M_1z)=(\det M_2)\,p_Y(M_2z)
\end{equation}
for almost every $z\in\Omega$. For $T=X,Y,Z$, the convex function $V_T$
is finite and continuous on the open set $\dom V_T$. Hence $p_T$ is
continuous on $\dom V_T$ by~\eqref{tilt}. It follows from~\eqref{domain-images}
that~\eqref{density-comparison} holds for every $z\in\Omega$.
For $(i,T)\in\{(1,X),(2,Y)\}$, we take logarithms in~\eqref{density-comparison}
and use~\eqref{tilt} to obtain
\[
 H(z)-V_T(M_i z)
 =(\xi_Z-M_i^\T\xi_T)\cdot z+\log\frac{\Z_T}{(\det M_i)\Z_Z}
 =:\ell_i(z).
\]
For any affine functions $\varphi,\psi\colon\R^n\to\R$, it follows
from~\eqref{affine-tilt} and~\eqref{deficit} that
\begin{equation}\label{affine-deficit}
 \D(F,G,H,A+\varphi,B+\psi)=\D(F,G,H,A,B).
\end{equation}
In particular, the substitutions
\begin{equation}\label{extremal-affine}
 A(x)\mapsto A(x)+\frac{\ell_1(M_1^{-1}x)}{c},\qquad
 B(y)\mapsto B(y)+\frac{\ell_2(M_2^{-1}y)}{c}
\end{equation}
preserve $\D$ and give
\begin{equation}\label{densities}
 H(z)=F(M_1z)+cA(M_1z)=G(M_2z)+cB(M_2z),\qquad z\in\Omega.
\end{equation}

Adding the two expressions for $H(z)$ in~\eqref{densities} and using
\eqref{contact} and $2-s=c>0$, we obtain
\begin{equation}\label{Tsplit}
 H(z)=\frac{2H(z)-F(M_1z)-G(M_2z)}{c}=A(M_1z)+B(M_2z).
\end{equation}

For $f\in\{F,G,H,A,B\}$, since $f$ is convex and $\dom f$ is open, we have
\[
 f'(w;e):=\lim_{t\downarrow0}\frac{f(w+te)-f(w)}{t}\in\R
 \qquad\text{for }w\in\dom f,\quad e\in\R^n.
\]
Fix $z\in\Omega$ and let $x=M_1z$, $y=M_2z$.
For $u\in E_2$, $v\in E_1$ and sufficiently small $t>0$, subtracting
\eqref{contact} from~\eqref{constraint} at $(x+tu,y)$ and $(x,y+tv)$, we have
\begin{equation}\label{contact-increments}
 \begin{aligned}
 F(x+tu)-F(x)&\geqslant s\big(H(z+tu)-H(z)\big),\\
 G(y+tv)-G(y)&\geqslant s\big(H(z+tv)-H(z)\big).
 \end{aligned}
\end{equation}
By~\eqref{matrix-split}, $M_1u=\frac{1}{s}u$ and $M_2v=\frac{1}{s}v$.
Dividing~\eqref{contact-increments} by $t$, letting $t\downarrow0$
and using~\eqref{densities}, we have
\begin{align*}
 F'(x;u)&\geqslant sH'(z;u)=F'(x;u)+cA'(x;u),\\
 G'(y;v)&\geqslant sH'(z;v)=G'(y;v)+cB'(y;v).
\end{align*}
By $c>0$ and \eqref{domain-images}, we have
$A'(x;u)\leqslant0$ on $\Omega_1$ and $B'(y;v)\leqslant0$ on $\Omega_2$.
Since  $A$ is convex  on $\Omega_1$ and $B$ is convex on $\Omega_2$, it follows that
\begin{align*}
 A(x)-A(x')&\leqslant A'(x;x-x')\leqslant0
 \quad\text{for }x,x'\in\Omega_1\text{ with}\ x-x'\in E_2,\\
 B(y)-B(y')&\leqslant B'(y;y-y')\leqslant0
 \quad\text{for }y,y'\in\Omega_2\text{ with}\ y-y'\in E_1.
\end{align*}
Since $x-x'\in E_2$ is equivalent to $x'-x\in E_2$, we have $A(x)-A(x')\geqslant0$, and hence $A(x)=A(x')$. Similarly, $B(y)=B(y')$.
By~\eqref{family}, we may take $x'=\Pi_1x$ and $y'=\Pi_2y$. Thus
\begin{equation}\label{components}
 A(x)=A(\Pi_1x)=:A_0(\Pi_1x),\qquad B(y)=B(\Pi_2y)=:B_0(\Pi_2y).
\end{equation}
The restrictions $A_0$ and $B_0$ are convex on $U_1$ and $U_2$, respectively.
Substituting~\eqref{components} into~\eqref{Tsplit} and~\eqref{densities}
and using~\eqref{matrix-split} and $1-c=r$, we obtain
\begin{equation}\label{extreme}
 \begin{aligned}
 H(z)&=A_0\Big(\frac{r}{s}\Pi_1z\Big)+B_0\Big(\frac{r}{s}\Pi_2z\Big)
       \quad\text{for }z\in\Omega,\\
 F(x)&=H(M_1^{-1}x)-cA(x)=rA_0(\Pi_1x)+B_0(r\Pi_2x)
       \quad\text{for }x\in\Omega_1,\\
 G(y)&=H(M_2^{-1}y)-cB(y)=A_0(r\Pi_1y)+rB_0(\Pi_2y)
       \quad\text{for }y\in\Omega_2.
 \end{aligned}
\end{equation}

\proofstep{3}
Compute $\min\D$ and characterize equality in~\eqref{main}.

By~\eqref{family}, the four functions in~\eqref{scaled} are finite precisely
when $rx_1\in U_1$ and $rx_2\in U_2$, or equivalently $x\in\frac{1}{s}\Omega$.
For $x\in\frac{1}{s}\Omega$, \eqref{components}, \eqref{extreme} and $r+c=1$ give
\begin{align*}
 (F+cA)(rx_1+x_2)&=(r+c)A_0(rx_1)+B_0(rx_2)\\
 &=A_0(rx_1)+(r+c)B_0(rx_2)=(G+cB)(x_1+rx_2)\\
 &=H(sx)=(A+B)(rx).
\end{align*}
For $x\notin\frac{1}{s}\Omega$, all four terms in~\eqref{scaled} equal $+\infty$.

Write $n_i=\dim E_i$. For any complementary subspaces $E_1,E_2$, the maps
$x\mapsto rx_1+x_2$ and $x\mapsto x_1+rx_2$ have determinants $r^{n_1}$
and $r^{n_2}$, respectively. By~\eqref{Z-def},
$\Z(V\circ T)=\frac{\Z(V)}{|\det T|}$ for every invertible linear map $T$.
Applying the change of variables formula to~\eqref{scaled} gives
\begin{equation}\label{scaled-masses}
 \frac{\Z_X}{r^{n_1}}=\frac{\Z_Y}{r^{n_2}}
 =\frac{\Z_Z}{s^n}=\frac{\Z_W}{r^n}.
\end{equation}
Substituting~\eqref{scaled-masses} into~\eqref{deficit} and using
$s+c=2$ and $n_1+n_2=n$, we obtain
\begin{equation}\label{scaled-deficit}
 \D=n\big(s\log s+(c-1)\log r\big)=n(s\log s-r\log r).
\end{equation}
Since the substitutions in~\eqref{extremal-affine} preserve $\D$ by~\eqref{affine-deficit},
we have $\min \D=n(s\log s-r\log r)$.
Hence, by~\eqref{deficit},
\[
 \frac{\Z(H)^s\Z(A+B)^c}{\Z(F+cA)\Z(G+cB)}
 =\e^{\D}\geqslant\e^{\min\D}=\left(\frac{s^s}{r^r}\right)^n.
\]

If equality holds in~\eqref{main}, then $\D=\min\D$.
By~\eqref{family}, \eqref{components} and~\eqref{extreme},
\eqref{scaled} holds after the substitutions
in~\eqref{extremal-affine}, since the equality condition
in~\eqref{scaled} is invariant under invertible linear
transformations.

Conversely, suppose~\eqref{scaled} holds after adding affine functions
to $A$ and $B$. By~\eqref{affine-deficit}, we may compute $\D$ using
the modified $A$ and $B$. Since $E_1$ and $E_2$ are complementary,
\eqref{scaled} gives~\eqref{scaled-masses} and hence~\eqref{scaled-deficit}.
Thus $\D=\min\D$ and equality holds in~\eqref{main}.
\end{proof}

\vskip 25pt
\section{\bf Proofs of the main results}\label{geometry}
\vskip 5pt

To apply Theorem~\ref{functional-thm} in the proof of
Theorem~\ref{thm:optimized}, put
\begin{equation}\label{parameters}
 s=1+r,\qquad c=1-r,\qquad C_s=\frac{s^s}{r^r},\qquad 0<r<1.
\end{equation}
For $K\in\Ko$ and an invertible matrix $D$, the substitution $y=Dx$ gives
\begin{equation}\label{psi-linear}
 \Psi(DK)=|\det D|\min_{\xi\in\R^n}\int_K\e^{(D^\T\xi)\cdot x}\dd x
 =|\det D|\Psi(K).
\end{equation}
For $K,L\in\Ko$, put $\alpha=\Psi(K+L)^{\frac{1}{n}}$ and
$\beta=\Psi(K\cap L)^{\frac{1}{n}}$. Since $2(K\cap L)\subseteq K+L$,
the monotonicity of $\Psi$ under inclusion (Section~\ref{prelim})
and~\eqref{psi-linear} give
\[
 \alpha\geqslant\Psi\big(2(K\cap L)\big)^{\frac{1}{n}}=2\beta.
\]
By~\eqref{parameters}, we have
\begin{align*}
 \frac{\alpha^s\beta^c}{C_s}
 &=\frac{\alpha\beta}{s}\left(\frac{r\alpha}{s\beta}\right)^r,\quad \text{and}\quad
 \frac{\de}{\de r}\log\frac{\alpha^s\beta^c}{C_s}=\log\frac{r\alpha}{s\beta}.
\end{align*}
If $\alpha>2\beta$, then $r\alpha-s\beta=r(\alpha-\beta)-\beta$
changes sign at $r=\frac{\beta}{\alpha-\beta}$.
Hence
\[
 \min_{0<r<1}\frac{\alpha^s\beta^c}{C_s}
 =\left.\frac{\alpha\beta}{s}\right|_{r=\frac{\beta}{\alpha-\beta}}
 =\beta(\alpha-\beta).
\]
If $\alpha=2\beta$, then $r\alpha<s\beta$ for $0<r<1$ and
\[
 \lim_{r\uparrow1}\frac{\alpha^s\beta^c}{C_s}
 =\frac{\alpha^2}{4}=\beta(\alpha-\beta).
\]
Thus
\begin{equation}\label{scalar}
 \inf_{0<r<1}\frac{\alpha^s\beta^c}{C_s}=\beta(\alpha-\beta).
\end{equation}

Let $K,L$ be as in~\eqref{classif}. Replacing $(r,K_1,K_2)$
by $(r^{-1},rK_2,rK_1)$ if necessary, we may assume that $r\leqslant1$.
Since $\intr K\ne\varnothing$ and $\dim K_1+\dim K_2=n$,
$\R^n=\operatorname{span}K_1\oplus\operatorname{span}K_2$.
Since $K_i$ is convex and $0\in K_i$, we have $rK_i\subseteq K_i$
and $K_i+rK_i=(1+r)K_i$ for $i=1,2$.
For $x_i\in\operatorname{span}K_i$, the maps $x_1+x_2\mapsto rx_1+x_2$
and $x_1+x_2\mapsto x_1+rx_2$ have determinants
$r^{\dim K_1}$ and $r^{\dim K_2}$, respectively.
By~\eqref{classif} and~\eqref{psi-linear},
\begin{align}
 K\cap L&=r(K_1+K_2),\qquad K+L=(1+r)(K_1+K_2),\label{product-bodies}\\
 \Psi(K)\Psi(L)&=r^{\dim K_1+\dim K_2}\Psi(K_1+K_2)^2
 =r^n\Psi(K_1+K_2)^2.\label{product-psi}
\end{align}

In the following, we prove the main results.
\begin{proof}[Proof of Theorem~\ref{thm:optimized}]
	Fix $0<r<1$ and let $s,c,C_s$ be as in~\eqref{parameters}.
	
	\proofstep{1} Prove the inequality.
	
Let $K,L\in\Ko$ and set $\Omega_1=\intr K$ and $\Omega_2=\intr L$. Then
\[
\overline{\Omega_1+\Omega_2}=K+L,\qquad \overline{\Omega_1\cap\Omega_2}=K\cap L.
\]
Let
\begin{align*}
	&F(x)=A(x)=0 \text{ for }x\in\Omega_1, \quad F(x)=A(x)=+\infty \text{ for }x\notin\Omega_1,\\
	&G(y)=B(y)=0 \text{ for }y\in\Omega_2, \quad G(y)=B(y)=+\infty \text{ for }y\notin\Omega_2,\\
	&H(z)=0 \text{ for }z\in\Omega_1+\Omega_2, \quad \quad H(z)=+\infty \text{ for }z\notin\Omega_1+\Omega_2.
\end{align*}
 Then~\eqref{constraint} holds with equality, and
\begin{align*}
 &\Z(F+cA)
 =\inf_{\xi\in\R^n}\int_{\Omega_1}\e^{\xi\cdot x}\dd x
  =\inf_{\xi\in\R^n}\int_K\e^{\xi\cdot x}\dd x
  =\Psi(K),\\
 &\Z(G+cB)
 =\inf_{\xi\in\R^n}\int_{\Omega_2}\e^{\xi\cdot x}\dd x
  =\inf_{\xi\in\R^n}\int_L\e^{\xi\cdot x}\dd x
  =\Psi(L),\\
 &\Z(H)
 =\inf_{\xi\in\R^n}\int_{\Omega_1+\Omega_2}\e^{\xi\cdot x}\dd x
  =\inf_{\xi\in\R^n}\int_{K+L}\e^{\xi\cdot x}\dd x
  =\Psi(K+L),\\
 &\Z(A+B)
 =\inf_{\xi\in\R^n}\int_{\Omega_1\cap\Omega_2}\e^{\xi\cdot x}\dd x
  =\inf_{\xi\in\R^n}\int_{K\cap L}\e^{\xi\cdot x}\dd x
  =\Psi(K\cap L).
\end{align*}
By Theorem~\ref{functional-thm}, for every $0<r<1$, we have
\begin{align}\label{equC}
	  \Psi(K+L)^s\Psi(K\cap L)^c
	 =&\Z(H)^s\Z(A+B)^c\\
	 \nonumber\geqslant& C_s^n\Z(F+cA)\Z(G+cB)=C_s^n\Psi(K)\Psi(L).
\end{align}
Hence, by~\eqref{scalar},
\begin{align*}
 \big(\Psi(K)\Psi(L)\big)^{\frac{1}{n}}
 &\leqslant \inf_{0<r<1}
 \frac{\Psi(K+L)^{\frac{s}{n}}\Psi(K\cap L)^{\frac{c}{n}}}{C_s}\\
 &=\Psi(K\cap L)^{\frac{1}{n}}
 \left(\Psi(K+L)^{\frac{1}{n}}-\Psi(K\cap L)^{\frac{1}{n}}\right).
\end{align*}
By $\Psi(K\cap L)^{\frac{1}{n}}>0$, we obtain
\[
 \Psi(K+L)^{\frac{1}{n}}
 \geqslant \Psi(K\cap L)^{\frac{1}{n}}
 +\left(\frac{\Psi(K)\Psi(L)}{\Psi(K\cap L)}\right)^{\frac{1}{n}}.
\]

\proofstep{2} Characterize the equality condition.

Suppose equality holds in~\eqref{opt}. If $K=L$, then~\eqref{classif}
holds with $r=1$, $K_1=K$ and $K_2=\{0\}$.

Assume $K\ne L$. Then $K\cap L$ is a proper subset of at least one
of $K$ and $L$. By equality in~\eqref{opt} and the strict monotonicity
of $\Psi$ proved in Section~\ref{prelim},
\[
 0<r:=\frac{\Psi(K\cap L)^{\frac{1}{n}}}
 {\Psi(K+L)^{\frac{1}{n}}-\Psi(K\cap L)^{\frac{1}{n}}}
 =\left(\frac{\Psi(K\cap L)^2}{\Psi(K)\Psi(L)}\right)^{\frac{1}{n}}<1.
\]
The infimum in~\eqref{scalar} is attained at this $r$. Hence
\begin{align*}
 &\frac{\Psi(K+L)^{\frac{s}{n}}\Psi(K\cap L)^{\frac{c}{n}}}{C_s}\\
 =&\Psi(K\cap L)^{\frac{1}{n}}
 \left(\Psi(K+L)^{\frac{1}{n}}-\Psi(K\cap L)^{\frac{1}{n}}\right)\\
 =&\big(\Psi(K)\Psi(L)\big)^{\frac{1}{n}}.
\end{align*}
Thus equality holds in \eqref{equC} and hence in \eqref{main}.
Undoing the linear change of variables in the proof of
Theorem~\ref{functional-thm}, we obtain from \eqref{family} that
\[
 \Omega_1=U_1+\frac{1}{r}U_2,\qquad
 \Omega_2=\frac{1}{r}U_1+U_2,
\]
where $U_1$ and $U_2$ are open convex neighborhoods of the origin
in complementary subspaces $E_1$ and $E_2$ of $\R^n$, respectively.

Since $U_i\subseteq\Omega_i$, each $U_i$ is bounded.
Thus $K_i:=\frac{1}{r}\overline{U_i}$ is a compact convex subset of $E_i$.
Taking closures yields
\[
 K=rK_1+K_2,\qquad L=K_1+rK_2,
\]
as required in \eqref{classif}.

Conversely, if $L=aK$ with $a>0$, then~\eqref{classif} holds with
\[
 (r,K_1,K_2)=
 \begin{cases}
  (a,\{0\},K),&0<a\leqslant1,\\
  \big(\frac{1}{a},L,\{0\}\big),&a>1.
 \end{cases}
\]
For every pair in~\eqref{classif}, it follows from~\eqref{psi-linear},
\eqref{product-bodies} and~\eqref{product-psi} that
\begin{align*}
 &\Psi(K\cap L)^{\frac{1}{n}}
 +\left(\frac{\Psi(K)\Psi(L)}{\Psi(K\cap L)}\right)^{\frac{1}{n}}=r\Psi(K_1+K_2)^{\frac{1}{n}}+\Psi(K_1+K_2)^{\frac{1}{n}}=\Psi(K+L)^{\frac{1}{n}},
\end{align*}
as desired.
\end{proof}

\begin{proof}[Proof of Theorem~\ref{thm:volume}]
For $K,L\in\Kn$, let
\[
 g(t)=t^{\frac{1}{n}}+\left(\frac{|K|\,|L|}{t}\right)^{\frac{1}{n}},
 \qquad t>0.
\]
Observe that $g$ is strictly decreasing on $(0,\sqrt{|K|\,|L|}]$ and that
\[
 0<\Psi(\widetilde K\cap\widetilde L)
 \leqslant|\widetilde K\cap\widetilde L|
 \leqslant M(K,L)\leqslant\sqrt{|K|\,|L|}.
\]
Since $\Psi(\widetilde K)=|K|$ and $\Psi(\widetilde L)=|L|$,
it follows from Theorem~\ref{thm:optimized} that
\begin{equation}\label{chain}
 \begin{aligned}
 |K+L|^{\frac{1}{n}}
 &=|\widetilde K+\widetilde L|^{\frac{1}{n}}
 \geqslant\Psi(\widetilde K+\widetilde L)^{\frac{1}{n}}\\
 &\geqslant g\big(\Psi(\widetilde K\cap\widetilde L)\big)
 \geqslant g\big(|\widetilde K\cap\widetilde L|\big)
 \geqslant g\big(M(K,L)\big).
 \end{aligned}
\end{equation}

Equality in either~\eqref{dar} or~\eqref{original} forces equality
in~\eqref{opt} for $\widetilde K$ and $\widetilde L$.
By Theorem~\ref{thm:optimized}, the pair $(\widetilde K,\widetilde L)$
has the form~\eqref{classif}.

Conversely, suppose that $\widetilde K=rK_1+K_2$ and $\widetilde L=K_1+rK_2$
as in~\eqref{classif}, where we may assume that $r\leqslant1$.
For $z=z_1+z_2$ with $z_i\in\operatorname{span}K_i$, we have by~\eqref{product-bodies}
\[
 \widetilde K\cap(\widetilde L+z)
 \subseteq rK_1+(rK_2+z_2)
 =(\widetilde K\cap\widetilde L)+z_2.
\]
Hence $M(K,L)=|\widetilde K\cap\widetilde L|=r^n|K_1+K_2|$.
Scaling the two factors separately yields $|K|\,|L|=r^n|K_1+K_2|^2$.
Thus
\[
 g\big(M(K,L)\big)=g\big(|\widetilde K\cap\widetilde L|\big)
 =(1+r)|K_1+K_2|^{\frac{1}{n}}=|K+L|^{\frac{1}{n}}.\qedhere
\]
\end{proof}

\begin{remark}
If either body is strictly convex, Theorem~\ref{thm:optimized} implies
that equality in~\eqref{opt} forces $L$ to be a positive dilate of $K$.
Indeed, in~\eqref{classif} a zero-dimensional
factor gives positive dilates, whereas two positive-dimensional factors
give line segments on the boundaries of both bodies.
\end{remark}

\begin{theorem}\label{thm:equivalence}
The following statements are equivalent.
\begin{enumerate}
 \item[\textup{(i)}] For every $n\geqslant 2$, and all $K,L\in\Kn$
 \[
  |K+L|^{\frac{1}{n}}\geqslant M(K,L)^{\frac{1}{n}}
  +\left(\frac{|K|\,|L|}{M(K,L)}\right)^{\frac{1}{n}}.
 \]
 \item[\textup{(ii)}] For every $n\geqslant 2$, and all $K,L\in\Kn$,
 \begin{equation*}
 	|K+L|^{\frac{1}{n}}\geqslant |\widetilde K\cap \widetilde L|^{\frac{1}{n}}
 	+\left(\frac{|K|\,|L|}{|\widetilde K\cap \widetilde L|}\right)^{\frac{1}{n}}.
 \end{equation*}
 \item[\textup{(iii)}] For every $n\geqslant 2$, and all $K,L\in\Ko$,
 \[
  \Psi(K+L)^{\frac{1}{n}}
  \geqslant\Psi(K\cap L)^{\frac{1}{n}}
  +\left(\frac{\Psi(K)\Psi(L)}{\Psi(K\cap L)}\right)^{\frac{1}{n}}.
 \]
\end{enumerate}
\end{theorem}

\begin{proof}
By~\eqref{chain}, \textup{(iii)} implies \textup{(ii)}, which in turn
implies \textup{(i)}.

In the following, we show that \textup{(i)} implies \textup{(iii)}.
Assume \textup{(i)} holds. 

For an integer $m\geqslant2$, let
\[
 H_m=\left\{(x_1,\ldots,x_m)\in(\R^n)^m:
             \sum_{i=1}^m x_i=0\right\},\quad \text{and}\quad d_m=n(m-1).
\]
For $K,L\in\Ko$, write $K_m=K^m\cap H_m$ and $L_m=L^m\cap H_m$.
We claim that
\begin{equation}\label{rate}
 |K_m|_{d_m}^{\frac{1}{d_m}}\longrightarrow\Psi(K)^{\frac{1}{n}}
 \qquad\text{as }m\to\infty.
\end{equation}
Let $\xi_K$ be the minimizer in the definition of $\Psi(K)$ and set
\[
 p(x)=\frac{\ii_K(x)\e^{\xi_K\cdot x}}{\Psi(K)},\qquad q_m=p^{*m}.
\]
For $x=(x_1,\ldots,x_{m-1})\in(\R^n)^{m-1}$, let $Sx=\sum_{i=1}^{m-1}x_i$.
Since $SS^\T=(m-1)I_n$, the parametrization $x\mapsto(x,-Sx)$ of $H_m$
has Jacobian
\[
 \sqrt{\det(I_{d_m}+S^\T S)}
 =\sqrt{\det(I_n+SS^\T)}=m^{\frac{n}{2}}.
\]
For $(x_1,\ldots,x_m)\in H_m$, we have
\begin{align*}
 \prod_{i=1}^m \e^{\xi_K\cdot x_i}
 &=\e^{\xi_K\cdot\sum_{i=1}^m x_i}=\e^0=1,\qquad
 \prod_{i=1}^m p(x_i)=\frac{1}{\Psi(K)^m}\prod_{i=1}^m\ii_K(x_i).
\end{align*}
Taking $x_m=-Sx$, we obtain
\begin{align*}
 |K_m|_{d_m}
 &=m^{\frac{n}{2}}\int_{K^{m-1}}\ii_K(-Sx)\dd x\\
 &=m^{\frac{n}{2}}\Psi(K)^m
 \int_{(\R^n)^{m-1}}p(-Sx)\prod_{i=1}^{m-1}p(x_i)\dd x\\
 &=m^{\frac{n}{2}}\Psi(K)^m q_m(0).
\end{align*}
Since $p$ is bounded and centered, $q_m$ is continuous and
centered for $m\geqslant2$. For $y\in\intr(mK)$, 
\[
 \left.
 p\left(y-\sum_{i=1}^{m-1}x_i\right)\prod_{i=1}^{m-1}p(x_i)
 \right|_{x_1=\cdots=x_{m-1}=\frac{y}{m}}
 =p\left(\frac{y}{m}\right)^m>0.
\]
By continuity, we have
\[
 q_m(y)=\int_{(\R^n)^{m-1}}
 p\left(y-\sum_{i=1}^{m-1}x_i\right)
 \prod_{i=1}^{m-1}p(x_i)\dd x>0.
\]

Since $p$ is log-concave, repeated application of
Pr\'ekopa's theorem~\cite[Theorem~7]{Pr} shows that $q_m=p^{*m}$ is
log-concave. Thus $\frac{1}{q_m}=\e^{-\log q_m}$ is convex on
$\intr(mK)$. Jensen's inequality gives
\[
 \frac{1}{q_m(0)}\leqslant\int_{\intr(mK)}\frac{1}{q_m(y)}q_m(y)\dd y
 =m^n|K|.
\]
Thus
\[
 \frac{1}{m^n|K|}\leqslant q_m(0)\leqslant\|p\|_\infty,
 \qquad q_m(0)^{\frac{1}{d_m}}\longrightarrow1.
\]
Since $d_m=n(m-1)$, we obtain~\eqref{rate} from
\[
 |K_m|_{d_m}^{\frac{1}{d_m}}
 =m^{\frac{1}{2(m-1)}}\Psi(K)^{\frac{m}{d_m}}q_m(0)^{\frac{1}{d_m}}
 \longrightarrow\Psi(K)^{\frac{1}{n}}.
\]

 By the
Brunn--Minkowski inequality, the function $ f(z)=|K_m\cap(L_m+z)|_{d_m}^{\frac{1}{d_m}}$ is concave on $K_m+(-L_m).$ Define $ \sigma\colon H_m\to H_m$ by $\sigma(z_1,\ldots,z_m)=(z_2,\ldots,z_m,z_1)$.
Since $\sigma$ is orthogonal on $H_m$ and $
\sigma K_m=K_m$ and $\sigma L_m=L_m$, we have
$f(\sigma z)=f(z)$. So, by Jensen's inequality, for $z\in K_m+(-L_m)$, we have
\[
 f(0)=f\Big(\frac{1}{m}\sum_{j=1}^m\sigma^j z\Big)
 \geqslant\frac{1}{m}\sum_{j=1}^m f(\sigma^j z)=f(z).
\]
Thus,
\[ M(K_m,L_m)
=\max_{z\in H_m}|K_m\cap(L_m+z)|_{d_m}=f(0)^{d_m}=|K_m\cap L_m|_{d_m}=|(K\cap L)_m|_{d_m}. \]
Combining this with $ K_m+L_m\subseteq(K+L)_m$, applying~\eqref{original} in $H_m$ gives
\[
 |(K+L)_m|_{d_m}^{\frac{1}{d_m}}
 \geqslant |(K\cap L)_m|_{d_m}^{\frac{1}{d_m}}
 +\left(\frac{|K_m|_{d_m}|L_m|_{d_m}}{|(K\cap L)_m|_{d_m}}\right)^{\frac{1}{d_m}}.
\]
Letting $m\to\infty$ and using~\eqref{rate}, it follows that
 \[
\Psi(K+L)^{\frac{1}{n}}
\geqslant\Psi(K\cap L)^{\frac{1}{n}}
+\left(\frac{\Psi(K)\Psi(L)}{\Psi(K\cap L)}\right)^{\frac{1}{n}}.
\]
That is,  \textup{(iii)} holds.
\end{proof}

\vskip 25pt
\section{\bf An entropic \texorpdfstring{$B$}{B}-theorem}\label{entropy}
\vskip 5pt
Let $Z$ be a random vector with a log-concave density $\rho$ on $\R^n$.
Its R\'enyi entropy of order $p$ is
\[
 h_p(Z)=\frac{1}{1-p}\log\int_{\R^n}\rho^p\dd z
 \qquad\text{for }0<p<\infty,\ p\ne1.
\]
The Shannon entropy and the entropy of order $\infty$ are given by
\[
 h_1(Z)=-\int_{\R^n}\rho\log\rho\dd z,\qquad
 h_\infty(Z)=-\log\|\rho\|_\infty.
\]
Here $0\log 0=0$. By Lemma~\ref{tail-estimate} applied to a suitable
translate of $\rho$, these entropies are finite.

Write $\gamma_n$ for the standard Gaussian measure on $\R^n$.
The classical $B$-theorem, conjectured by Banaszczyk and proved by
Cordero-Erausquin, Fradelizi and Maurey~\cite{CFM}, states that
$t\mapsto\log\gamma_n(\e^tL)$ is concave on $\R$ for every
origin-symmetric $L\in\Kn$.

To express this result in terms of $h_\infty$, let $X\sim\mu$ have a
log-concave density on $\R^n$. For $L\in\Kn$,
let $U_L$ be uniformly distributed on $L$ and independent of $X$.
The density of $X-\e^tU_L$ is $z\mapsto\frac{\mu(\e^tL+z)}{\e^{nt}|L|}$.
Since this density is continuous and vanishes at infinity, we have
\begin{equation}\label{entropy-infty}
 h_\infty(X-\e^tU_L)=nt+\log|L|-\log\max_{z\in\R^n}\mu(\e^tL+z).
\end{equation}

If $\mu=\gamma_n$ and $L=-L$, the function $z\mapsto\gamma_n(\e^tL+z)$
is even and log-concave and hence attains its maximum at the origin.
Thus, in this case, the classical $B$-theorem is equivalent to the
convexity of $t\mapsto h_\infty(X-\e^tU_L)$.

In this section we prove the following extension of the $B$-theorem
to R\'enyi entropy of every order.

\begin{theorem}\label{entropic-B}
Let $X_1,\ldots,X_k$ be independent random vectors with log-concave
densities on $\R^{d_1},\ldots,\R^{d_k}$, respectively. If the linear maps
$L_i:\R^{d_i}\to\R^n$ satisfy $\sum_{i=1}^k L_i(\R^{d_i})=\R^n$,
then the function
\[
 (t_1,\ldots,t_k)\longmapsto h_p\Big(\sum_{i=1}^k \e^{t_i}L_iX_i\Big)
\]
is convex on $\R^k$ for every $0<p\leqslant\infty$.
\end{theorem}

By Theorem~\ref{entropic-B} and \eqref{entropy-infty}, the function
\[
 t\longmapsto\log\max_{z\in\R^n}\mu(\e^tL+z)
\]
is concave on $\R$. Taking $\mu$ to be the uniform probability measure
on $K\in\Kn$, we conclude that $M(K,\e^tL)$ is log-concave in $t$.

In independent work, Pandis~\cite[Theorem~2.8]{Pandis} proved the convexity asserted in
Theorem~\ref{entropic-B} for $p\in{\{2,3,\ldots\}\cup\{\infty\}}$.
For all other $p\geqslant1$, he obtained the corresponding convexity
inequality up to an additive error~\cite[Proposition~2.10]{Pandis}.
In both results, the $X_i$ are assumed to be symmetric only when $p>2$.

\subsection{A matrix inequality and a variance bound}\label{entropy-estimates}
We begin the proof of Theorem~\ref{entropic-B} with two estimates for log-concave measures.

Let $Y\sim\mu$, where $\de\mu=\e^{-U}\dd y$ is a centered
probability measure on $\R^\ell$ and $U$ is smooth and
satisfies~\eqref{uniform}. Write $H_U=D^2U$ and $\mathcal H=W^{1,2}(\mu;\R^\ell)$.
Both estimates involve the quadratic form
\[
 \mathcal E_U(F)=\E\tr(H_U^{-1}DF\,\tau\,DF^\T)
 \quad\text{for }F\in\mathcal H,
\]
where $\tau$ is given by~\eqref{coordinates}.

\begin{lemma}\label{entropy-matrix}
If $F\in\mathcal H$ and $N=\E[F(Y)Y^\T]$, then
$\tr(N^2)\leqslant\mathcal E_U(F)$.
\end{lemma}

\begin{proof}
Write $\Sigma=\Sigma_Y$, $A=\Sigma^{\frac12}N\Sigma^{-\frac12}$ and $S=\sym A$.
For $M=\Sigma^{\frac12}S\Sigma^{-\frac12}$, we have
$M\Sigma=\Sigma M^\T$ and $\tr(M^2)=\|S\|^2$. Hence, by Theorem~\ref{linear-thm},
\[
 \|S\|^4=|A:S|^2=|N:M|^2=|\E[F(Y)\cdot MY]|^2
 \leqslant\|S\|^2\mathcal E_U(F).
\]
It follows that
\[
 \tr(N^2)=\tr(A^2)=\|S\|^2-\|A-S\|^2\leqslant\|S\|^2\leqslant\mathcal E_U(F).
 \qedhere
\]
\end{proof}

\begin{lemma}\label{entropy-variance}
For $f\in W^{1,2}(\mu)$ and $F\in\mathcal H$,
\begin{equation}\label{affine-variance}
 \operatorname{Var}\big(f(Y)-\E[F(Y)]\cdot Y\big)
 \leqslant \E H_U^{-1}[\nabla f-F]+\mathcal E_U(F).
\end{equation}
\end{lemma}

\begin{proof}
Let $g(y)=f(y)-\E[F(Y)]\cdot y$. To estimate $\operatorname{Var}(g(Y))$
by duality, we first show that
\begin{equation}\label{entropy-dual}
 |\E[gr]|^2\leqslant\big(\E H_U^{-1}[\nabla f-F]+\mathcal E_U(F)\big)\E r^2
 \quad\text{for }r=\A h,\quad h\in C_c^\infty(\R^\ell).
\end{equation}

Write $W=\tau\nabla h$ and $W_0=W-\E W$. Since $r=\delta W$, integration
by parts as in Step~1 of the proof of Lemma~\ref{range} yields
\[
 \begin{aligned}
 \E[gr]&=\E[\nabla g\cdot W]
 =\E[(\nabla f-F)\cdot W]+\E[F\cdot W_0],\\
 \E r^2&=\E[\nabla r\cdot W]
 =\E H_U[W]+\E\tr((DW)^2).
 \end{aligned}
\]
By the Cauchy--Schwarz inequality, it suffices to prove that
\[
 |\E[F\cdot W_0]|^2\leqslant\mathcal E_U(F)\,\E\tr((DW)^2).
\]

By~\eqref{coordinates}, $W\circ\nabla\phi=\nabla(h\circ\nabla\phi)$,
and hence $DW\,\tau$ is symmetric. Applying~\eqref{stein} to the
components of $W$, we obtain
\[
 \E[W_0Y^\T]=\E[WY^\T]=\E[DW\,\tau].
\]
Since this matrix is symmetric and $\E W_0=0$, we have $W_0\perp\mathcal R$.

Lemma~\ref{range} therefore yields test fields $v_j$ such that
$W_j=\mathcal Lv_j\to W_0$ in $\mathcal H$. Write
\[
 u_j=v_j-\Pi v_j,\qquad P_j=\tau\sym Dv_j=\tau\sym Du_j,\qquad T_j=P_j\tau.
\]
Since $\E W_j=0$, it follows from~\eqref{stein} and~\eqref{weak} that
\[
 \mathfrak b(W_j,v_j)=\mathfrak b(W_j,u_j)
 =\E[DW_j:(Du_j\,\tau)]-\E\tr(P_j^2).
\]

By~\eqref{v-bound}, $\|u_j\|_{\mathcal H}+\|P_j\|_2=O(1)$.
Applying~\eqref{compact-energy} to $v_j$ and using $DW_j\to DW_0=DW$ in $L^2$,
we obtain
\begin{align*}
 \E\tr(H_U T_jmT_j)
 &\leqslant\E\tr(DW_j\,P_j)+\E[DW_j:(Du_j\,\tau)]-\E\tr(P_j^2)\\
 &=2\E\tr(DW\,P_j)-\E\tr(P_j^2)+o(1)\\
 &=\E\tr((DW)^2)-\E\tr((DW-P_j)^2)+o(1)\\
 &\leqslant\E\tr((DW)^2)+o(1).
\end{align*}
Indeed, by the symmetry of $DW\,\tau$ and $P_j\tau$,
\[
 \begin{aligned}
 DW:(Du_j\,\tau)&=(DW\,\tau):\sym Du_j=\tr(DW\,P_j),\\
 \tr((DW-P_j)^2)&=\|\tau^{-\frac12}(DW-P_j)\tau^{\frac12}\|^2\geqslant0.
 \end{aligned}
\]

Thus, by~\eqref{weak} and~\eqref{pairing-bound},
\[
 |\E[F\cdot W_j]|^2=|\E[DF:T_j]|^2
 \leqslant\mathcal E_U(F)\big(\E\tr((DW)^2)+o(1)\big).
\]
Letting $j\to\infty$ yields the required bound for $\E[F\cdot W_0]$
and hence~\eqref{entropy-dual}.

To extend~\eqref{entropy-dual} by density, let $q\in L^2(\mu)$ be orthogonal to $\A(C_c^\infty(\R^\ell))$.
The formal symmetry of $\A$ implies that $\A q=0$ in the sense of distributions.
By~\eqref{map-bounds} and elliptic regularity~\cite[Corollary~7.20]{Grubb},
$q$ is smooth. Testing this equation with $\chi^2q$, where $\chi$ is as
in Step~3 of the proof of Lemma~\ref{range}, we obtain
\[
 \E[\chi^2\tau[\nabla q]]\leqslant4\E[q^2\tau[\nabla\chi]]
 \leqslant\frac{C}{R^2}\|q\|_2^2\longrightarrow0.
\]
Since $\chi=1$ on $RB^\ell$, $q$ is constant. Thus~\eqref{entropy-dual}
holds for every $r\in L^2(\mu)$ with $\E r=0$.
Taking $r=g-\E g$ yields~\eqref{affine-variance}.
\end{proof}

\subsection{The second variation of entropy}\label{entropy-variation}
Let $d=\sum_i d_i$ and $X=(X_1,\ldots,X_k)$. To prove
Theorem~\ref{entropic-B}, it suffices to show that $s\mapsto h_p(Z_s)$
is convex for all $t,b\in\R^k$, where
\[
 Z_s=\sum_{i=1}^k\e^{t_i+sb_i}L_iX_i=L\e^{sB}X,\qquad
 B=\diag(b_1I_{d_1},\ldots,b_kI_{d_k}),
\]
and $Lx=\sum_i\e^{t_i}L_ix_i$ for $x\in\R^d$.
If $d=n$, then $L$ is invertible and a change of variables yields
$h_p(Z_s)=h_p(Z_0)+s\tr B$.
We may therefore assume that $\ell=d-n>0$.

Suppose first that $X$ has density $\e^{-V}$, where $V(x)=\sum_i V_i(x_i)$
is smooth and satisfies the Hessian bounds in~\eqref{uniform}.
Let $\rho_s=\e^{-\varphi_s}$ denote the density of $Z_s$.
Suppressing the dependence on $s$, we write
\[
 v(z)=\E[\dot Z_s\mid Z_s=z],\qquad a(z)=\E[\ddot Z_s\mid Z_s=z],\qquad
 C(z)=\cov(\dot Z_s\mid Z_s=z).
\]
Dots denote differentiation with respect to $s$, while $D$, $\nabla$
and $\operatorname{div}$ act on the variable $z$.
We take the divergence of a matrix row by row.

To compute $\rho_s$, let $T:\R^\ell\to\ker L$ be a linear isometry and write
$L^+=L^\T(LL^\T)^{-1}$. The change of variables
$(z,y)=(L\e^{sB}x,T^\T\e^{sB}x)$ gives $\e^{sB}x=L^+z+Ty$ and hence
\begin{equation}\label{entropy-density}
 \rho_s(z)=\frac{\e^{-s\tr B}}{\sqrt{\det(LL^\T)}}
 \int_{\R^\ell}\e^{-V_s(z,y)}\dd y,\qquad
 V_s(z,y)=V\big(\e^{-sB}(L^+ z+Ty)\big).
\end{equation}
For $s$ in a fixed compact interval, we have
$2\alpha I\leqslant D^2_{z,y}V_s\leqslant\beta I$ for some
$\alpha,\beta>0$. Since $V_s(z,y)-\frac{\alpha}{2}|z|^2$ is uniformly convex,
Pr\'ekopa's theorem~\cite[Theorem~6]{Pr} implies that
$z\mapsto\e^{\frac{\alpha}{2}|z|^2}\rho_s(z)$ is log-concave.
Hence $H:=D^2\varphi\geqslant\alpha I$.

Write $g=\nabla\varphi$, $u=\operatorname{div}v$ and
\[
 G=\operatorname{div}a-\tr((Dv)^2)+\tr(CH),\qquad
 R=\operatorname{div}(\operatorname{div} C).
\]
Let $\E_p$ and $\operatorname{Var}_p$ denote expectation and variance
under the density $q_p=\rho^p/\int_{\R^n}\rho^p\dd z$.

\begin{lemma}\label{entropy-variation-lemma}
For every $0<p<\infty$,
\begin{equation}\label{entropy-second}
 \frac{d^2}{ds^2}h_p(Z_s)
 =\E_p G+(1-p)\Big(\frac1p\E_p R+\operatorname{Var}_p u\Big).
\end{equation}
\end{lemma}

\begin{proof}
We divide the proof into three steps.

\proofstep{1}
We justify the differentiations and integrations by parts below.
Let $r_s(z,y)$ be the joint density of $(Z_s,T^\T\e^{sB}X)$.
In the coordinates of~\eqref{entropy-density},
$\dot Z_s=LB(L^+z+Ty)$ and $\ddot Z_s=LB^2(L^+z+Ty)$.
Since $\E[\dot Z_s\dot Z_s^\T\mid Z_s=z]=v(z)v(z)^\T+C(z)$, we have
\[
 \rho_s(z)f(z)=\int_{\R^\ell} P(z,y)r_s(z,y)\dd y
 \quad\text{for }f=1,v,a,vv^\T+C,
\]
where in each case $P$ is a polynomial in $(z,y)$ independent of $s$.

For $s$ in a fixed compact interval, the Hessian bounds on $V_s$ imply that
\[
 c^{-1}\e^{-c(|z|^2+|y|^2)}\leqslant r_s(z,y)
 \leqslant c\e^{-\gamma(|z|^2+|y|^2)}
\]
for some $c,\gamma>0$. Integrating in $y$, we obtain
$c^{-1}\e^{-c|z|^2}\leqslant\rho_s(z)\leqslant c\e^{-\gamma|z|^2}$.
Since $D^2V$ is bounded, $\nabla V$ grows at most linearly.
It follows from~\eqref{entropy-density} and the chain rule that
\[
 D_{s,z}^j(P r_s)=O\big((1+|z|+|y|)^m r_s\big)
 \quad\text{for }j=0,1,2\text{ and some }m\geqslant1.
\]
The Gaussian upper bound on $r_s$ justifies differentiating the integral
for $\rho f$ twice.

To pass from $\rho f$ to $f$, we estimate the moments of the conditional
density $r_s(z,\cdot)/\rho_s(z)$. For sufficiently large $A$, the Gaussian bounds above imply that
\[
 \frac{r_s(z,y)}{\rho_s(z)}
 \leqslant c\e^{c|z|^2-\gamma|y|^2}
 \leqslant c\e^{-\frac{\gamma}{2}|y|^2}
 \quad\text{for }|y|\geqslant A|z|.
\]
Splitting the integral at $|y|=A|z|$ yields
\[
 \int_{\R^\ell}|y|^m\frac{r_s(z,y)}{\rho_s(z)}\dd y
 \leqslant (A|z|)^m+c\int_{\R^\ell}|y|^m\e^{-\frac{\gamma}{2}|y|^2}\dd y
 \leqslant c_m(1+|z|^m).
\]
Combining the conditional moment estimate with the bound on $D_{s,z}^j(P r_s)$,
we obtain
\[
 \frac{D_{s,z}^j(\rho f)}{\rho}
 =O\big((1+|z|)^m\big)\quad\text{for }j=0,1,2.
\]
It follows from the quotient rule and the Gaussian bounds on $\rho$ that
$\varphi,v,a,C$ and their derivatives up to order two grow at most polynomially
in $z$, locally uniformly in $s$.
The Gaussian decay of $\e^{-V}$ and $\rho^p$ now justifies differentiation and integration by parts.

\proofstep{2}
We show that $\frac{d}{ds}h_p(Z_s)=\E_p u$.
For $\psi\in C_c^\infty(\R^n)$, we have
\[
 \int_{\R^n}\psi\,\pa_s\rho\dd z
 =\frac{d}{ds}\E[\psi(Z_s)]
 =\E[\nabla\psi(Z_s)\cdot\dot Z_s]
 =\int_{\R^n}\nabla\psi\cdot v\,\rho\dd z.
\]
Integrating by parts and using $\rho=\e^{-\varphi}$, we obtain
\begin{equation}\label{entropy-transport}
 \pa_s\rho+\operatorname{div}(\rho v)=0
 \quad\text{or, equivalently,}\quad \D_s\varphi=u,
\end{equation}
where $\D_s=\pa_s+v\cdot\nabla$.

By~\eqref{entropy-transport}, $\pa_s(\rho^p)+\operatorname{div}(\rho^p v)=(1-p)u\rho^p$.
A second integration by parts yields
\[
 \frac{d}{ds}\int_{\R^n}f\rho^p\dd z
 =\int_{\R^n}\big(\D_s f+(1-p)fu\big)\rho^p\dd z
 \quad\text{for }f=1,\varphi,u.
\]
Taking $f=1$ for $p\ne1$ and $f=\varphi$ for $p=1$ proves the claim.

\proofstep{3}
Applying the quotient rule to $\E_p u$ and using Step~2, we obtain
\[
 \frac{d^2}{ds^2}h_p(Z_s)=\frac{d}{ds}\E_p u
 =\E_p[\D_s u]+(1-p)\operatorname{Var}_p u.
\]
By the product rule,
$\D_s u=\D_s(\operatorname{div}v)=\operatorname{div}(\D_s v)-\tr((Dv)^2)$.

To compute $\D_s v$, we differentiate the identity
$\E[(\dot Z_s-v(Z_s))\psi(Z_s)]=0$ for $\psi\in C_c^\infty(\R^n)$.
By the chain rule and the definitions of $v$ and $C$,
\[
 \E\Big[\frac{d}{ds}v(Z_s)\,\Big|\,Z_s=z\Big]=\D_s v(z),\qquad
 \E[(\dot Z_s-v(z))\dot Z_s^\T\mid Z_s=z]=C(z).
\]
Thus, conditioning on $Z_s$ yields
\[
 \int_{\R^n}\big((a-\D_s v)\psi+C\nabla\psi\big)\rho\dd z=0.
\]
Integration by parts gives
$\D_s v=a-\rho^{-1}\operatorname{div}(\rho C)=a-\operatorname{div}C+Cg$.

Taking the divergence and using
$\operatorname{div}(Cg)=\tr(CH)+g\cdot\operatorname{div}C$, we obtain
\begin{equation}\label{entropy-u}
 \D_s u=G-R+g\cdot\operatorname{div}C.
\end{equation}
Since $\nabla q_p=-p q_p g$, integration by parts yields
$\E_p[g\cdot\operatorname{div}C]=\frac1p\E_p R$.
It follows from~\eqref{entropy-u} that
$\E_p[\D_s u]=\E_p G+\frac{1-p}{p}\E_p R$, which proves~\eqref{entropy-second}.
\end{proof}

For $p=1$, $G\geqslant0$ suffices for convexity.
We also seek a lower bound for $\frac1p\E_p R+\operatorname{Var}_p u$ when $0<p<1$
and an upper bound when $1<p<\infty$.

\subsection{Proof of Theorem~\ref{entropic-B}}\label{entropy-fibers}
The first inequality below gives $G\geqslant0$ and, by integration by parts,
the lower bound. The second yields the upper bound via the Brascamp--Lieb inequality.

\begin{lemma}\label{entropy-pointwise}
If $V(x)=\sum_i V_i(x_i)$ is smooth and satisfies~\eqref{uniform}, then
\begin{equation}\label{entropy-bounds}
 \operatorname{div}a\geqslant\tr((Dv)^2),\qquad
 G-R\geqslant H^{-1}[\nabla u]
 \quad\text{for }(s,z)\in\R\times\R^n.
\end{equation}
\end{lemma}

\begin{proof}
Replacing $t$ by $t+sb$, we may assume that $s=0$. Fix $z\in\R^n$.
We divide the proof into three steps.

\proofstep{1}
We derive two identities for the conditional law of $X$ given $LX=z$.
With $\xi=g(z)$ fixed, replacing $V$ by
\[
 \widetilde V(x)=V(x)-\xi\cdot Lx+\log\E\e^{\xi\cdot LX}
\]
leaves this law unchanged, since $\xi\cdot Lx$ is constant on each fiber of $L$.
It also preserves independence, as $\xi\cdot Lx=\sum_i\e^{t_i}\xi\cdot L_ix_i$.
Moreover, at $s=0$,
\[
 D^2\widetilde V=D^2V,\qquad
 \widetilde g=g-\xi,\qquad \widetilde H=H,\qquad
 (\widetilde v,\widetilde a,\widetilde C)=(v,a,C).
\]
Thus~\eqref{entropy-bounds} remains unchanged, and we may assume that $g(z)=0$.

Let $\E_z$ and $\operatorname{Var}_z$ denote expectation and variance
conditional on $LX=z$, and write $\bar x=\bar x(z)=\E_z X$.
Since $L\bar x=z$, we may parametrize the fiber by $x=\bar x+Ty$.
Given $LX=z$, we have $X=\bar x+TY$, where $Y$ has the centered law
$\dd\mu(y)=\e^{-U(y)}\dd y$ with $U(y)=V(x)+\mathrm{const}$.
As $T$ is an isometry, $U$ also satisfies~\eqref{uniform}.

For $h\in\R^d$, we have $L(\bar x+h)=z+Lh$. Thus, by~\eqref{entropy-density},
\[
 \frac{\rho_0(z+Lh)}{\rho_0(z)}
 \begin{pmatrix}1\\\bar x(z+Lh)-\bar x-h\end{pmatrix}
 =\E_z\left[\begin{pmatrix}1\\TY\end{pmatrix}\e^{V(X)-V(X+h)}\right].
\]
Differentiating at $h=0$ and using $\nabla\rho_0(z)=-\rho_0(z)g(z)=0$ yields
\begin{equation}\label{fiber-derivatives}
 \E_z\nabla V(X)=0,\qquad I-(D\bar x)L=TQ,\qquad Q=\E_z[Y\nabla V(X)^\T].
\end{equation}

\proofstep{2}
We prove the first inequality in~\eqref{entropy-bounds}.
As $v=LB\bar x$ and $a=LB^2\bar x$, \eqref{fiber-derivatives} yields
\begin{align*}
 \operatorname{div}a-\tr((Dv)^2)
 &=\tr\big(LB(I-(D\bar x)L)B D\bar x\big)=\tr(LB\,TQ\,B D\bar x)\\
 &=\tr(QB(I-TQ)BT)=\tr(QB^2T)-\tr((QBT)^2).
\end{align*}

To compare the two traces, let $F(y)=-T^\T B\nabla V(\bar x+Ty)$.
The Hessian bounds imply $F\in\mathcal H$. By~\eqref{fiber-derivatives} and the chain rule,
\[
 \E_z F(Y)=0,\qquad \E_z[F(Y)Y^\T]=-(QBT)^\T,\qquad
 D_y F=-T^\T B H_V T.
\]

By Lemma~\ref{entropy-matrix}, it suffices to show that $\mathcal E_U(F)\leqslant\tr(QB^2T)$.
Since $H_U=T^\T H_V T$, completing the square yields
\[
 H_U^{-1}[T^\T H_V h]
 =H_V[h]-\min_{\eta\in\R^\ell}H_V[h-T\eta]
 \leqslant H_V[h]\qquad\text{for }h\in\R^d.
\]
Taking $h=BTq$ with $q\in\R^\ell$ and using $BH_V=H_VB$, we obtain
\[
 H_U^{-1}[D_yF\,q]=H_U^{-1}[T^\T H_V BTq]
 \leqslant H_V[BTq]=(T^\T H_V B^2T)[q].
\]

Applying~\eqref{stein} componentwise to $\nabla V(\bar x+Ty)$ gives
$Q=\E_z[\tau T^\T H_V]$. Thus, by~\eqref{fiber-derivatives},
\begin{equation}\label{fiber-energy}
 \tr((QBT)^2)\leqslant\mathcal E_U(F)
 \leqslant\E_z\tr(\tau T^\T H_VB^2T)
 =\tr(QB^2T)=\E_z[\nabla V(X)\cdot B^2X].
\end{equation}

\proofstep{3}
We prove the second inequality in~\eqref{entropy-bounds}.
Since $g(z)=0$, \eqref{entropy-transport} and~\eqref{entropy-u} give
$\D_s^2\varphi=\D_s u=G-R$ and $\D_s g=\nabla u-(Dv)^\T g=\nabla u$ at $(0,z)$.
Let $w=-H^{-1}\nabla u$ and choose $c\in\R^d$ with $Lc=v(z)+w$.
By the chain rule,
\begin{equation}\label{fiber-hessian}
 \begin{aligned}
 \left.\frac{d^2}{ds^2}\varphi_s(z+sLc)\right|_{s=0}
 &=\D_s^2\varphi+2w\cdot\D_s g+H[w]\\
 &=G-R-H^{-1}[\nabla u].
 \end{aligned}
\end{equation}

To evaluate the left-hand side of~\eqref{fiber-hessian}, let $W_s(y)=V(\e^{-sB}(x+sc))$.
Since $L(\bar x+sc)=z+sLc$, it follows from~\eqref{entropy-density} that
\[
 \varphi_s(z+sLc)-\varphi_0(z)=s\tr B-\log\E_z\e^{W_0(Y)-W_s(Y)}.
\]
Differentiating twice at $s=0$ and writing $f(y)=\dot W_0(y)=\nabla V(x)\cdot(c-Bx)$, we obtain
\[
 \begin{aligned}
 G-R-H^{-1}[\nabla u]
 &=\E_z\ddot W_0(Y)-\operatorname{Var}_z f\\
 &=\E_z H_V[c-BX]+\E_z[\nabla V(X)\cdot B^2X]-\operatorname{Var}_z f.
 \end{aligned}
\]
In the last equality we used~\eqref{fiber-derivatives} and the identity
$\ddot W_0(y)=H_V[c-Bx]+\nabla V(x)\cdot(B^2x-2Bc)$.

We apply Lemma~\ref{entropy-variance} with $F$ as in Step~2.
By the Hessian bounds and Gaussian decay, $f\in W^{1,2}(\mu)$.
Since $\E_z F(Y)=0$ and $\nabla_y f-F=T^\T H_V(c-Bx)$,
the bound for $H_U^{-1}[T^\T H_V h]$ at $h=c-Bx$ yields
$\operatorname{Var}_z f\leqslant\E_z H_V[c-BX]+\mathcal E_U(F)$.
Thus, by~\eqref{fiber-energy},
\[
 G-R-H^{-1}[\nabla u]\geqslant
 \E_z[\nabla V(X)\cdot B^2X]-\mathcal E_U(F)\geqslant0.
 \qedhere
\]
\end{proof}

\begin{proof}[Proof of Theorem~\ref{entropic-B}]
Suppose first that $V$ is smooth and satisfies~\eqref{uniform}.
By the first inequality in~\eqref{entropy-bounds}, $G\geqslant\tr(CH)\geqslant0$.
For $0<p<\infty$, integrating by parts twice and using $\nabla q_p=-p q_p g$, we obtain
\[
 \frac1p\E_p R=\E_p[g\cdot\operatorname{div}C]
 =p\E_p C[g]-\E_p\tr(CH)\geqslant-\E_p G.
\]
Since $D^2(-\log q_p)=pH$, the Brascamp--Lieb variance
inequality~\cite[Theorem~4.1]{BL} and the second inequality in~\eqref{entropy-bounds} imply that
\[
 p\operatorname{Var}_p u\leqslant\E_p H^{-1}[\nabla u]\leqslant\E_p(G-R).
\]
Consequently,
\[
 -\E_p G\leqslant\frac1p\E_p R+\operatorname{Var}_p u
 \leqslant\frac1p\E_p G.
\]
Using these bounds in~\eqref{entropy-second} according to the sign of $1-p$, we obtain
\[
 \frac{d^2}{ds^2}h_p(Z_s)\geqslant
 \min\Big\{p,\frac1p\Big\}\E_p G\geqslant0.
\]

In the general case, let $f$ denote the joint density of $X$.
For $\epsilon>0$, let $\eta_\epsilon$ be the centered Gaussian density on $\R^d$ with covariance $\epsilon I$.
Since $f$ and $\eta_\epsilon$ are product densities, so is
\[
 f_\epsilon(x)=c_\epsilon(f*\eta_\epsilon)(x)\e^{-\epsilon|x|^2/2},
 \qquad \int_{\R^d} f_\epsilon(x)\dd x=1.
\]
By Pr\'ekopa's theorem~\cite[Theorem~6]{Pr}, $f*\eta_\epsilon$ is log-concave.
On the other hand,
\[
 \e^{\frac{|x|^2}{2\epsilon}}(f*\eta_\epsilon)(x)
 =\int_{\R^d}\e^{\frac{x\cdot y}{\epsilon}}f(y)\eta_\epsilon(y)\dd y
\]
is log-convex as a Laplace transform. Hence
$\epsilon I\leqslant-D^2\log f_\epsilon\leqslant(\epsilon+\epsilon^{-1})I$.
Let $X_\epsilon$ have density $f_\epsilon$. By the smooth case,
$t\mapsto h_p(LX_\epsilon)$ is convex for $0<p<\infty$.

By Lemma~\ref{tail-estimate} applied to a translate of $f$, $f(x)\leqslant C\e^{-\alpha|x|}$.
For $0<\epsilon\leqslant1$,
\[
 (f*\eta_\epsilon)(x)
 =\int_{\R^d}f(x-\sqrt{\epsilon}\,y)\eta_1(y)\dd y
 \leqslant C\e^{-\alpha|x|}\int_{\R^d}\e^{\alpha|y|}\eta_1(y)\dd y
 =C'\e^{-\alpha|x|}.
\]
Since $f*\eta_\epsilon\to f$ almost everywhere, dominated convergence yields $c_\epsilon\to1$.

For fixed $t$, denote the densities of
$LX_\epsilon$ and $LX$ by $\rho_\epsilon$ and $\rho$, respectively.
Since $(z,y)\mapsto L^+z+Ty$ is invertible,
$f_\epsilon(L^+z+Ty)\to f(L^+z+Ty)$ for almost every $(z,y)$ with a common
bound $C_t\e^{-\alpha_t(|z|+|y|)}$. Applying Fubini's theorem and dominated
convergence in $y$ to~\eqref{entropy-density} at $s=0$, we obtain
\[
 \rho_\epsilon(z)\longrightarrow\rho(z)\quad\text{for almost every }z,
 \qquad \rho_\epsilon(z)\leqslant C_t\e^{-\alpha_t|z|}.
\]
Dominated convergence in $z$ now yields $h_p(LX_\epsilon)\to h_p(LX)$ for $0<p<\infty$.
For $p=1$ we use $|r\log r|\leqslant c\sqrt r$ on $[0,C_t]$.
Hence $t\mapsto h_p(LX)$ is convex.
The case $p=\infty$ follows from
\[
 h_p(LX)=\frac{p}{1-p}\log\|\rho\|_p
 \longrightarrow-\log\|\rho\|_\infty=h_\infty(LX)
 \quad\text{as }p\to\infty.\qedhere
\]
\end{proof}

\vskip 10pt
\noindent\textbf{AI use disclosure.} With the aid of GPT-5.6 Pro, GPT-6 Pro, GPT-6.2 Astra, GPT-6.3 Astra,
and HyProver, we obtained a first proof of Dar's conjecture.
This proof combined analytic and geometric methods with techniques
from equivariant topology and Hodge theory.
Building on this work, we developed a more direct analytic proof with
the assistance of GPT-6.3 Astra. This second proof, which we present
here, yields a functional extension of Dar's inequality together with
a characterization of the equality cases (Theorem~\ref{functional-thm}).

ChatGPT was also used in developing the proof of Theorem~\ref{entropic-B}
and in drafting an initial version of this paper.
We checked the proofs and rewrote the manuscript.
We take full responsibility for its contents.

\vskip 10pt
\bibliographystyle{amsplain}

\end{document}